\documentclass[11pt,a4paper]{article}
\usepackage[margin=30mm]{geometry}
\usepackage[T1]{fontenc}
\usepackage{lmodern,amsmath,amssymb,amsthm,graphicx,cite}
\usepackage{xcolor,booktabs,multirow,placeins}
\usepackage[caption=false]{subfig}
\usepackage{microtype}
\usepackage[hypertexnames=false,hidelinks]{hyperref}
\newtheorem{theorem}{Theorem}[section]
\newtheorem{proposition}[theorem]{Proposition}
\newtheorem{lemma}[theorem]{Lemma}
\newtheorem{corollary}[theorem]{Corollary}
\theoremstyle{remark}
\newtheorem{remark}[theorem]{Remark}
\newenvironment{namedproof}[1]{\begin{proof}[#1]}{\end{proof}}
\numberwithin{equation}{section}
\newcommand{\refcite}[1]{\cite{#1}}
\newcommand{\keywords}[1]{\par\noindent\textbf{Keywords.} #1\par}
\newcommand{\ccode}[1]{\noindent #1\par}
\hypersetup{pdftitle={Global Convex Recovery of Inclusion Conductivities in Electrical Impedance Tomography from Finitely Many Electrodes},pdfauthor={Kai Zhu, Min Zhong, and Bastian Harrach}}
\newcommand{\R}{\mathbb R}
\newcommand{\norm}[1]{\left\|#1\right\|}
\newcommand{\pair}[2]{\left\langle #1,#2\right\rangle}

\newcommand{\noiseRel}{{\delta_{\mathrm{rel}}}}

\newcommand{\stiffMat}[1]{{\mathbf A_{#1}}}

\title{\Large\bfseries Global convex recovery of inclusion conductivities\\
in electrical impedance tomography\\
from finitely many electrodes}
\author{Kai Zhu\thanks{Department of Mathematics, Southeast University, Nanjing, China, and
Institute for Mathematics, Goethe University Frankfurt, Frankfurt am Main, Germany.
\texttt{zhukaimath97@gmail.com}.}
\and Min Zhong\thanks{Department of Mathematics, Southeast University, Nanjing, China.
\texttt{min.zhong@seu.edu.cn}.}
\and Bastian Harrach\thanks{Corresponding author. Institute for Mathematics, Goethe University Frankfurt, Frankfurt am Main, Germany.
\texttt{harrach@math.uni-frankfurt.de}.}}
\date{}
\begin{document}
\maketitle
\begin{abstract}
We study the recovery of a constant conductivity on each of finitely many known, separated interior inclusions in electrical impedance tomography, with known background conductivity and contact impedance. We formulate reconstruction as a convex optimization problem that minimizes the sum of the inclusion conductivities subject to a semidefinite measurement constraint. Under suitable geometric and regularity assumptions, we establish unique recovery from exact continuum data and from complete electrode measurements on sufficiently fine arrays. For a prescribed electrode configuration, we derive finite sufficient tests for exact recovery and explicit Lipschitz stability bounds. Under these conditions, every minimizer of the noise-relaxed problem satisfies an error bound linear in the measurement noise. Numerical experiments illustrate the effects of measurement noise and discretization on conductivity recovery and explore the potential of the proposed approach in thoracic EIT and bubble-column monitoring.
\end{abstract}


\section{Introduction}\label{sec:intro}
Electrical impedance tomography (EIT) seeks to recover the electrical conductivity $\sigma$ inside a body from applied boundary currents and measured voltages \cite{Cheney1999,Borcea2002}. The interior electric potential $u$ satisfies
\[
 \nabla\cdot(\sigma\nabla u)=0\quad\text{in }\Omega,
\]
where $\Omega\subset\R^m$, $m\in\{2,3\}$, denotes the body. In the continuum model, the measurements are described by the Neumann-to-Dirichlet map, which maps a boundary current density to the resulting boundary potential. In practice, currents and voltages are measured through finitely many electrodes, and we use the complete electrode model (CEM) to account for electrode size and contact impedance. We consider conductivities that are constant on $n$ known, separated interior inclusions and equal to a known background outside them. The unknowns are the inclusion conductivities $\sigma=(\sigma_1,\ldots,\sigma_n)\in[a,b]^n$, where $0<a<b$; the common contact impedance is also assumed known. The precise continuum and electrode settings are given in Sections~\ref{sec:continuum} and~\ref{sec:cem}.

Our aim is to recover the conductivity values inside these known inclusions by convex optimization, with guarantees that hold throughout the prescribed parameter box. Let $F(\sigma)$ denote the full CEM current-to-voltage map and let $\widehat Y=F(\widehat\sigma)$ be the exact data for an unknown conductivity $\widehat\sigma\in[a,b]^n$. We study the minimization problem
\[
 \min_{\sigma\in[a,b]^n}\sum_{j=1}^n\sigma_j
 \quad\text{subject to}\quad F(\sigma)\preceq\widehat Y,
\]
where $\preceq$ denotes the Loewner order on self-adjoint operators. The objective is linear, and the feasible set is convex by operator convexity of $F$. In this paper, we establish uniqueness, Lipschitz stability and exact recovery by this convex formulation for continuum measurements and sufficiently fine CEM arrays under the stated geometric and regularity assumptions. For a prescribed electrode array, we derive finite sufficient tests that guarantee the same properties throughout $[a,b]^n$ and provide an explicit stability constant. Under either CEM criterion, $\widehat\sigma$ is the unique minimizer for exact data, and every minimizer of the noise-relaxed problem satisfies an error bound linear in the measurement noise.

The continuum inverse conductivity problem is known as Calder\'on's problem \cite{Calderon2006}. For isotropic conductivities, global uniqueness was established for smooth, strictly positive coefficients in dimensions $m\geq3$ \cite{SylvesterUhlmann1987} and for bounded measurable coefficients with a positive lower bound in two dimensions \cite{AstalaPaivarinta2006}. For anisotropic conductivities, the boundary map is invariant under changes of coordinates that fix the boundary, so uniqueness must be understood modulo this invariance. On bounded simply connected planar domains, bounded measurable, symmetric, uniformly elliptic conductivity tensors are determined up to quasiconformal changes of coordinates that fix the boundary \cite{AstalaLassasPaivarinta2005}. For isotropic conductivities, a logarithmic stability estimate holds under a priori regularity bounds \cite{Alessandrini1988}, while Lipschitz stability is available for piecewise constant conductivities on a suitable known partition \cite{AlessandriniVessella2005}.

For electrode measurements, the CEM forward problem is well posed \cite{Somersalo1992}. The approximation estimates in Refs.~\refcite{Hyvonen2009,Hyvonen2004} relate electrode measurements to the continuum boundary map as the electrode array is refined. For suitable finite-dimensional classes of piecewise analytic conductivities, sufficiently fine electrode arrays also yield uniqueness and Lipschitz stability for the inverse problem \cite{Harrach2019}.

Quantitative reconstruction in EIT often relies on regularized Newton-type iterations or the minimization of a nonconvex data-fitting functional. Convergence guarantees for such iterations typically require an initial guess sufficiently close to the true conductivity; a local convergence result for Newton regularization with electrode measurements is given in Ref.~\refcite{LechleiterRieder2008}. Sparsity penalties have been used to reconstruct localized conductivity perturbations \cite{JinKhanMaass2012}, and total variation penalties have been used to reconstruct conductivities with sharp interfaces \cite{Chung2005,ZhuJinWangZhong2026}. For the CEM, reduced basis techniques have been used to accelerate smoothed total variation reconstruction \cite{Hannukainen2026}. For piecewise constant radial conductivities with two unknown values, the noiseless least-squares functional has been shown to have no spurious critical points \cite{AlbertiRadial2026}.

For inclusion shape reconstruction, global reconstruction guarantees are available under suitable assumptions through the factorization method \cite{GebauerHyvonen2007,LechleiterHyvonenHakula2008}, the monotonicity method \cite{HarrachUllrich2013}, and monotonicity-based regularization \cite{GardeStaboulis2017}. Monotonicity relates increasing conductivity to decreasing boundary response and underlies resistance-matrix methods for inclusion detection \cite{TamburrinoRubinacci2002}. Localized potentials \cite{Gebauer2008,HarrachSeo2010} are a key tool in proving monotonicity-based shape reconstruction results. While global reconstruction guarantees are available for the shape of inclusions, analogous guarantees for recovering the conductivity values inside known inclusions from complete electrode measurements remain limited.

For finitely many unknown coefficients, convex semidefinite optimization provides a route to global recovery. Exact recovery by minimizing a linear objective under a nonlinear semidefinite constraint was established for an inverse Robin transmission problem \cite{Harrach2022} and for piecewise constant bulk conductivities from continuum measurements and sufficiently large Galerkin projections of the Neumann-to-Dirichlet map \cite{Harrach2023}. The latter result uses a suitably weighted linear objective and does not directly cover the CEM. Finite derivative tests for a Robin problem with prescribed shunt electrodes were developed in Ref.~\refcite{BrojatschHarrach2025}. For the CEM with known, separated inclusions, we first consider the sum of the inclusion conductivities and then allow positive weights. We prove recovery for sufficiently fine electrode arrays and provide finite sufficient tests for a prescribed array, together with explicit stability bounds when these tests hold.

The article is organized as follows. Section~\ref{sec:continuum} establishes uniqueness, stability and convex recovery for continuum measurements. Section~\ref{sec:cem} develops the corresponding CEM results and finite derivative tests. Section~\ref{sec:numerics} presents the numerical implementation and reconstruction experiments.

\section{Convex recovery from continuum measurements}\label{sec:continuum}
We first establish convex recovery and stability for the inclusion conductivities from the continuum Neumann-to-Dirichlet map.
\subsection{Conductivity model}\label{sec:geometry}
Let $\Omega\subset\R^m$, $m\in\{2,3\}$, be a bounded connected domain with smooth boundary and outward unit normal $\nu$. Throughout, $n\geq2$ denotes the number of inclusions with unknown conductivity. We use $dx$ for volume measure and $ds$ for surface measure. For a measurable boundary set $E$, $|E|$ denotes its $(m-1)$-dimensional measure: arclength when $m=2$ and area when $m=3$. The prescribed inclusions $P_1,\ldots,P_n\subset\Omega$ are nonempty connected open Lipschitz subdomains, satisfying
\begin{equation}\label{eq:pixel-separation}
 \overline{P_i}\cap\overline{P_j}=\varnothing\quad(i\ne j),
 \qquad \bigcup_{j=1}^n\overline{P_j}\Subset\Omega.
\end{equation}
Fix $0<a<b$ and a known background $\sigma_b\in L^\infty(\Omega)$ with $\operatorname*{ess\,inf}_{\Omega}\sigma_b>0$. The unknown conductivity has the form
\begin{equation}\label{eq:conductivity}
 \sigma(x)=
 \begin{cases}
  \sigma_j,&x\in P_j,\quad j=1,\ldots,n,\\
  \sigma_b(x),&x\in\Omega\setminus\bigcup_{j=1}^nP_j,
 \end{cases}
 \qquad(\sigma_1,\ldots,\sigma_n)\in[a,b]^n.
\end{equation}
With the background fixed, we identify the coefficient with its inclusion conductivities $\sigma=(\sigma_1,\ldots,\sigma_n)$ and set
\[
 \mathcal F=\{\sigma\text{ given by \eqref{eq:conductivity}}:
                    (\sigma_1,\ldots,\sigma_n)\in[a,b]^n\}.
\]
A direction $v\in\R^n$ denotes the perturbation $\sum_{j=1}^n v_j\chi_{P_j}$, which vanishes in the background and has $L^\infty(\Omega)$ norm $\norm{v}_\infty$. The family $\mathcal F$ is compact in $L^\infty(\Omega)$ and lies in a finite-dimensional affine space. Its elements satisfy
\begin{equation}\label{eq:ellipticity}
 0<\min\{a,\operatorname*{ess\,inf}_{\Omega}\sigma_b\}\leq\sigma(x)\leq\max\{b,\|\sigma_b\|_{L^\infty(\Omega)}\}
 \quad\text{a.e. in }\Omega.
\end{equation}
The spatial dimension, domain, number and geometry of the inclusions, background and bounds remain fixed. All spaces are real. Vector inequalities are componentwise, and $\norm{\cdot}_\infty$ is the maximum norm on the $n$ conductivity values.

\subsection{The Neumann-to-Dirichlet map}\label{sec:ntd-model}
For each conductivity in \eqref{eq:conductivity}, we describe the boundary measurements by the Neumann-to-Dirichlet map on a fixed nonempty relatively open set $\Sigma\subseteq\partial\Omega$. A current density $g$ is applied on $\Sigma$, with $\int_\Sigma g\,ds=0$, and the remaining boundary is insulated. The corresponding potential satisfies the EIT boundary value problem
\begin{equation}\label{eq:continuum-boundary}
 \nabla\cdot(\sigma\nabla u_\sigma^g)=0\quad\text{in }\Omega,
 \qquad
 \sigma\partial_\nu u_\sigma^g\big|_{\partial\Omega}
 =\begin{cases}
   g,&\text{on }\Sigma,\\
   0,&\text{on }\partial\Omega\setminus\Sigma.
  \end{cases}
\end{equation}
We fix the additive constant by $\int_\Sigma u_\sigma^g\,ds=0$ and understand \eqref{eq:continuum-boundary} in the weak sense:
\begin{equation}\label{eq:continuum-weak}
 \int_\Omega\sigma\nabla u_\sigma^g\cdot\nabla w\,dx
 =\int_\Sigma g\,w\,ds,
 \qquad w\in H^1(\Omega).
\end{equation}
We use the spaces
\[
 \begin{aligned}
 L^2_\diamond(\Sigma)
 =\left\{g\in L^2(\Sigma):\int_\Sigma g\,ds=0\right\},\qquad
 H^1_\diamond(\Omega)
 =\left\{u\in H^1(\Omega):\int_\Sigma u\,ds=0\right\}.
 \end{aligned}
\]
Boundary integrals of $H^1$ functions are understood through their traces. Let $L^\infty_+(\Omega)$ denote the essentially bounded conductivities with positive essential infimum. For each $\sigma\in L^\infty_+(\Omega)$ and $g\in L^2_\diamond(\Sigma)$, the weak problem \eqref{eq:continuum-weak} has a unique solution in $H^1_\diamond(\Omega)$. This defines the Neumann-to-Dirichlet map
\[
 \Lambda(\sigma):L^2_\diamond(\Sigma)\longrightarrow L^2_\diamond(\Sigma),
 \qquad \Lambda(\sigma)g=u_\sigma^g|_\Sigma.
\]
Each $\Lambda(\sigma)$ is compact and self-adjoint. The fixed boundary $\Sigma$ is suppressed in the notation.

We write $\mathcal L(X,Y)$ for bounded linear operators, with $\mathcal L(X)=\mathcal L(X,X)$, and denote the induced operator norm by $\norm{\cdot}$. The pairing $\pair{\cdot}{\cdot}$ on boundary currents is the $L^2(\Sigma)$ inner product. For self-adjoint operators, the Loewner order $B\preceq C$ means that $\pair{(C-B)g}{g}\geq0$ for all $g\in L^2_\diamond(\Sigma)$. We also set
\[
 \lambda_{\max}(B)
 =\sup_{\substack{g\in L^2_\diamond(\Sigma)\\\norm{g}_{L^2(\Sigma)}=1}}
       \pair{Bg}{g}.
\]
The same order and spectral notation will be used for self-adjoint operators on the Euclidean electrode current space. We denote the identity operator by $\mathrm I$.

The map $\sigma\mapsto\Lambda(\sigma)$ is continuously Fr\'echet differentiable; see Refs.~\refcite{Harrach2019,Harrach2023}. For the conductivity family \eqref{eq:conductivity}, its derivative $\Lambda'(\sigma)v$ satisfies
\begin{equation}\label{eq:continuum-derivative}
 \pair{(\Lambda'(\sigma)v)g}{f}
 =-\sum_{j=1}^nv_j\int_{P_j}
       \nabla u_\sigma^g\cdot\nabla u_\sigma^f\,dx.
\end{equation}
Here $f,g\in L^2_\diamond(\Sigma)$ and $v\in\R^n$. For fixed $\sigma$ and $g$, write $u'[v]$ for the directional derivative of $u_\sigma^g$. Differentiating \eqref{eq:continuum-weak} gives $u'[v]\in H^1_\diamond(\Omega)$ with
\[
 \int_\Omega\sigma\nabla u'[v]\cdot\nabla w\,dx
 =-\sum_{j=1}^nv_j\int_{P_j}\nabla u_\sigma^g\cdot\nabla w\,dx,
 \qquad w\in H^1_\diamond(\Omega).
\]
Since $(\Lambda'(\sigma)v)g=u'[v]|_\Sigma$, testing with $u_\sigma^f$ proves \eqref{eq:continuum-derivative}. The derivative operators are compact and self-adjoint, and $\Lambda'$ is continuous. 

The monotonicity and convexity properties below are standard; see Refs.~\refcite{Harrach2019,Harrach2023}. For completeness, we give a short variational proof.

\begin{lemma}[Monotonicity and convexity]\label{lem:continuum-order}
The map $\Lambda$ is monotone decreasing and Loewner convex. For $\sigma,\widetilde\sigma\in[a,b]^n$, $0\leq t\leq1$, and $v,w\in\R^n$,
\begin{align}
 \sigma\leq\widetilde\sigma&\quad\Longrightarrow\quad
       \Lambda(\sigma)\succeq\Lambda(\widetilde\sigma),\label{eq:continuum-monotonicity}\\
 \Lambda((1-t)\sigma+t\widetilde\sigma)&\preceq
       (1-t)\Lambda(\sigma)+t\Lambda(\widetilde\sigma),\label{eq:continuum-convexity}\\
 v\leq w&\quad\Longrightarrow\quad
       \Lambda'(\sigma)v\succeq\Lambda'(\sigma)w,\label{eq:continuum-derivative-order}\\
 \Lambda(\widetilde\sigma)-\Lambda(\sigma)&\succeq
       \Lambda'(\sigma)(\widetilde\sigma-\sigma).\label{eq:continuum-tangent}
\end{align}
\end{lemma}
\begin{proof}
Let $g\in L^2_\diamond(\Sigma)$. Testing \eqref{eq:continuum-weak} with $u_\sigma^g$ and $u_{\widetilde\sigma}^g$ gives
\[
 \begin{aligned}
 \pair{(\Lambda(\widetilde\sigma)-\Lambda(\sigma))g}{g}
 =-\int_\Omega(\widetilde\sigma-\sigma)|\nabla u_\sigma^g|^2\,dx+\int_\Omega\widetilde\sigma
       |\nabla(u_{\widetilde\sigma}^g-u_\sigma^g)|^2\,dx.
 \end{aligned}
\]
The remainder is nonnegative. By \eqref{eq:continuum-derivative}, exchanging $\sigma$ and $\widetilde\sigma$ gives the two-sided comparison
\[
 \begin{aligned}
 \Lambda'(\sigma)(\widetilde\sigma-\sigma)
 \preceq\Lambda(\widetilde\sigma)-\Lambda(\sigma)
 \preceq\Lambda'(\widetilde\sigma)(\widetilde\sigma-\sigma).
 \end{aligned}
\]
The first inequality is \eqref{eq:continuum-tangent}. If $\sigma\leq\widetilde\sigma$, the upper bound is negative semidefinite, which proves \eqref{eq:continuum-monotonicity}. For $v\leq w$, the energy formula gives
\[
 \pair{\bigl(\Lambda'(\sigma)v-\Lambda'(\sigma)w\bigr)g}{g}
 =\sum_{j=1}^n(w_j-v_j)\int_{P_j}|\nabla u_\sigma^g|^2\,dx
 \geq0,
\]
which proves \eqref{eq:continuum-derivative-order}.

For $\sigma_t=(1-t)\sigma+t\widetilde\sigma$, the two tangent inequalities at $\sigma_t$ yield
\[
 \begin{aligned}
 (1-t)\Lambda(\sigma)+t\Lambda(\widetilde\sigma)-\Lambda(\sigma_t)
 \succeq\Lambda'(\sigma_t)\bigl((1-t)\sigma+t\widetilde\sigma-\sigma_t\bigr)=0.
 \end{aligned}
\]
This is \eqref{eq:continuum-convexity}.
\end{proof}

\subsection{Uniqueness, stability and convex recovery}\label{sec:continuum-results}
For exact data $\widehat Y$, we formulate recovery as a convex nonlinear semidefinite programming problem. We minimize the sum of the inclusion conductivities over $[a,b]^n$ subject to the operator inequality $\widehat Y-\Lambda(\sigma)\succeq0$. The same constant controls the stability of the inverse map and the reconstruction error for noisy data. Section~\ref{sec:localization} establishes the directional estimate from which both bounds follow in Section~\ref{sec:continuum-proof}.

To define the stability constant, we consider normalized perturbations that leave the objective unchanged. Let
\begin{equation}\label{eq:critical-section}
 \mathcal S_n=\left\{w\in\R^n:\sum_{j=1}^n w_j=0,
                         \ \norm{w}_\infty=1\right\}.
\end{equation}
This compact set is the relative boundary of the hyperplane section $\{w:\sum_jw_j=0\}\cap[-1,1]^n$; the normalization excludes the zero direction.

\begin{theorem}[Uniqueness and Lipschitz stability]
\label{thm:continuum-stability}
Let $\Omega\subset\R^m$, $m\in\{2,3\}$, be a bounded connected domain with smooth boundary, and let $0<a<b$. Let $P_1,\ldots,P_n\Subset\Omega$ be nonempty connected Lipschitz subdomains with pairwise disjoint closures, and assume that the common exterior $D:=\Omega\setminus\bigcup_{j=1}^n\overline{P_j}$ is connected. Assume that the known background $\sigma_b\in L^\infty(\Omega)$ satisfies $\operatorname*{ess\,inf}_{\Omega}\sigma_b>0$ and that $\sigma_b|_D$ extends to a Lipschitz continuous function on $\overline D$. Fix a nonempty relatively open $\Sigma\subseteq\partial\Omega$, and let $\Lambda$ be the Neumann-to-Dirichlet map for \eqref{eq:conductivity}. With $\mathcal S_n$ as in \eqref{eq:critical-section}, set
\begin{equation}\label{eq:mu}
    \mu:=\min_{\sigma\in[a,b]^n}
    \min_{w\in\mathcal S_n}
    \lambda_{\max}(\Lambda'(\sigma)w).
\end{equation}
Then $\mu>0$ and, for every 
$\sigma,\widetilde\sigma\in[a,b]^n$ and $v\in\R^n$,
\begin{align}
    \norm{\widetilde\sigma-\sigma}_\infty
    &\leq\mu^{-1}
    \norm{\Lambda(\widetilde\sigma)-\Lambda(\sigma)},
    \label{eq:continuum-inverse}\\
    \norm{v}_\infty
    &\leq\mu^{-1}\norm{\Lambda'(\sigma)v}.
    \label{eq:continuum-linearized}
\end{align}
The constant $\mu$ depends only on 
$\Omega$, $\Sigma$, $P_1,\ldots,P_n$, $\sigma_b$ and $a,b$.
In particular, $\Lambda$ is injective on $[a,b]^n$, 
and $\Lambda'(\sigma)$ is injective for every 
$\sigma\in[a,b]^n$.
\end{theorem}

\begin{theorem}\label{thm:continuum-exact}
Under the hypotheses of Theorem~\ref{thm:continuum-stability}, let $\widehat\sigma\in[a,b]^n$ and $\widehat Y=\Lambda(\widehat\sigma)$. The problem
\[
 \min_{\sigma\in[a,b]^n}\sum_{j=1}^n\sigma_j
 \quad\text{subject to}\quad
 \Lambda(\sigma)\preceq\widehat Y
\]
is convex and has the unique minimizer $\widehat\sigma$.
\end{theorem}

For noisy data $Y^\delta$ with known error bound $\delta$, we replace the exact upper bound in the constraint by $Y^\delta+\delta\mathrm I$.

\begin{corollary}\label{cor:continuum-noise}
Under the hypotheses of Theorem~\ref{thm:continuum-stability}, let $\widehat\sigma\in[a,b]^n$ and $\widehat Y=\Lambda(\widehat\sigma)$. Suppose that $Y^\delta\in\mathcal L(L^2_\diamond(\Sigma))$ is self-adjoint and
\[
 \norm{Y^\delta-\widehat Y}\leq\delta,
 \qquad\delta\geq0.
\]
The problem
\[
 \min_{\sigma\in[a,b]^n}\sum_{j=1}^n\sigma_j
 \quad\text{subject to}\quad
 \Lambda(\sigma)\preceq Y^\delta+\delta\mathrm I
\]
is convex, admits a minimizer, and every minimizer $\sigma^\delta$ satisfies
\[
 \norm{\sigma^\delta-\widehat\sigma}_\infty\leq 2\delta/\mu.
\]
Here, \(\mu\) is the stability margin in \eqref{eq:mu}.
\end{corollary}

\subsection{Converse monotonicity from localized potentials}\label{sec:localization}
Lemma~\ref{lem:continuum-order} gives convexity of the feasible set. To show that the true conductivity uniquely minimizes the objective for exact data, we establish the following converse monotonicity property for $\sigma,\widetilde\sigma\in[a,b]^n$:
\begin{equation}\label{eq:continuum-converse}
 \Lambda(\widetilde\sigma)\preceq\Lambda(\sigma),\quad
 \widetilde\sigma\ne\sigma
 \quad\Longrightarrow\quad
 \sum_{j=1}^n\widetilde\sigma_j>\sum_{j=1}^n\sigma_j.
\end{equation}
At $\sigma=\widehat\sigma$, this relation excludes every other feasible conductivity from having an equal or smaller objective.

To prove \eqref{eq:continuum-converse}, take $v=\widetilde\sigma-\sigma\ne0$ with $\sum_jv_j\leq0$. By \eqref{eq:continuum-tangent} of Lemma~\ref{lem:continuum-order},
\[
 \Lambda(\widetilde\sigma)-\Lambda(\sigma)\succeq\Lambda'(\sigma)v.
\]
Thus it suffices to prove
\begin{equation}\label{eq:cone-positivity-target}
 v\ne0,\quad\sum_{j=1}^n v_j\leq0
 \quad\Longrightarrow\quad
 \lambda_{\max}(\Lambda'(\sigma)v)>0,
 \qquad\sigma\in[a,b]^n.
\end{equation}

We first prove \eqref{eq:cone-positivity-target} for the normalized zero-sum directions $w\in\mathcal S_n$ and obtain a lower bound uniform in $\sigma$ and $w$.
We use the localized-potential construction in Theorem~2.7 of Ref.~\refcite{Gebauer2008} to concentrate energy in an inclusion corresponding to a negative component of the direction while suppressing it in the remaining inclusions. The assumptions of Theorem~\ref{thm:continuum-stability} give disjoint closures of these two regions and a connected common exterior $D$ reaching $\Sigma$. Since $\sigma=\sigma_b$ in $D$, the background regularity ensures the required interior and boundary unique continuation; see Remark~\ref{rem:background-ucp}.
For a disconnected union of the remaining {inclusions}, Poincar\'e's inequality is applied modulo constants on each Lipschitz component.
\begin{lemma}\label{lem:continuum-margin}
Under the hypotheses of Theorem~\ref{thm:continuum-stability}, the margin in \eqref{eq:mu} is strictly positive.
\end{lemma}
\begin{proof}
Fix $\sigma\in[a,b]^n$ and $w\in\mathcal S_n$. Since $w$ is nonzero and its components sum to zero, choose $j$ with $w_j<0$. For this inclusion, take localized currents $g_k\in L^2_\diamond(\Sigma)$ such that
\[
 \int_{P_j}|\nabla u_\sigma^{g_k}|^2\,dx\longrightarrow\infty,
 \qquad
 \sum_{i\ne j}\int_{P_i}|\nabla u_\sigma^{g_k}|^2\,dx\longrightarrow0.
\]
Consequently, \eqref{eq:continuum-derivative} gives
\[
 \begin{aligned}
 \pair{(\Lambda'(\sigma)w)g_k}{g_k}
 &=-\sum_{i=1}^n w_i\int_{P_i}|\nabla u_\sigma^{g_k}|^2\,dx\\
 &\geq(-w_j)\int_{P_j}|\nabla u_\sigma^{g_k}|^2\,dx
       -\sum_{i\ne j}\int_{P_i}|\nabla u_\sigma^{g_k}|^2\,dx
 \longrightarrow\infty.
 \end{aligned}
\]
For sufficiently large $k$ the quadratic form is positive. Normalizing one such $g_k$ gives $\lambda_{\max}(\Lambda'(\sigma)w)>0$.

To obtain a positive lower bound uniform in both $\sigma$ and $w$, let $\sigma_1,\sigma_2\in[a,b]^n$ and $w_1,w_2\in\mathcal S_n$. The Rayleigh-quotient definition gives
\[
 \begin{aligned}
 &\bigl|\lambda_{\max}(\Lambda'(\sigma_1)w_1)
       -\lambda_{\max}(\Lambda'(\sigma_2)w_2)\bigr|\\
 &\qquad\leq\norm{\Lambda'(\sigma_1)w_1-\Lambda'(\sigma_2)w_2}\\
 &\qquad\leq\norm{(\Lambda'(\sigma_1)-\Lambda'(\sigma_2))w_1}
            +\norm{\Lambda'(\sigma_2)(w_1-w_2)}.
 \end{aligned}
\]
By continuity of $\Lambda'$ and linearity in $w$, the estimate above gives joint continuity of $(\sigma,w)\mapsto\lambda_{\max}(\Lambda'(\sigma)w)$. This positive function attains its minimum on the compact set $[a,b]^n\times\mathcal S_n$, so $\mu>0$.
\end{proof}

\begin{remark}\label{rem:background-ucp}
The localized-potential argument above requires unique continuation
only in the common exterior $D$, including uniqueness from zero
Cauchy data on $\Sigma$. The assumption
$\sigma_b|_D\in C^{0,1}(\overline D)$ is sufficient for this property (see Theorem~2.7 of Ref.~\refcite{Gebauer2008}), and conductivity jumps across the
inclusion boundaries are allowed. In two dimensions, this regularity
assumption can be dropped by virtue of unique continuation for bounded
uniformly elliptic conductivities \cite{Alessandrini2012UCP},
together with a zero-extension argument across $\Sigma$.
\end{remark}

To extend the bound to $\sum_j v_j\leq0$, we compare each nonzero $v$ with a zero-sum vector of the same maximum norm. The componentwise comparison gives the required operator inequality by \eqref{eq:continuum-derivative-order}.

\begin{lemma}[Converse monotonicity]\label{lem:directional}
Under the hypotheses of Lemma~\ref{lem:continuum-margin}, for every $\sigma\in[a,b]^n$ and $v\in\R^n$,
\begin{equation}\label{eq:continuum-cone}
 \sum_{j=1}^n v_j\leq0
 \quad\Longrightarrow\quad
 \lambda_{\max}(\Lambda'(\sigma)v)\geq\mu\norm{v}_\infty.
\end{equation}
In particular, \eqref{eq:continuum-converse} holds.
\end{lemma}
\begin{proof}
The case $v=0$ is trivial. Suppose $v\ne0$ and $\sum_jv_j\leq0$. We construct a vector $w\geq v$ with zero component sum while preserving the maximum norm. Set $r=\norm{v}_\infty>0$ and choose $k$ with $|v_k|=r$. Define the path
\[
 x_k(t)=v_k,\qquad
 x_i(t)=(1-t)v_i+tr\quad(i\ne k),\qquad 0\leq t\leq1.
\]
Each coordinate is nondecreasing and remains in $[-r,r]$, whereas $|x_k(t)|=r$ throughout. Thus $x(t)\geq v$ and $\norm{x(t)}_\infty=r$ for every $t$; the path stays on a face of the cube $[-r,r]^n$.

The component sum is continuous in $t$ and satisfies
\[
 \sum_{j=1}^n x_j(0)=\sum_{j=1}^n v_j\leq0,
 \qquad
 \sum_{j=1}^n x_j(1)=v_k+(n-1)r\geq(n-2)r\geq0.
\]
By the intermediate value theorem, some $t_*\in[0,1]$ gives $\sum_jx_j(t_*)=0$. Set $w=x(t_*)$. The path preserves the maximum norm and is nondecreasing in each coordinate, so
\begin{equation}\label{eq:boundary-reduction}
 w\geq v,\qquad \sum_{j=1}^n w_j=0,
 \qquad\norm{w}_\infty=r,\qquad w/r\in\mathcal S_n.
\end{equation}
By derivative order, linearity and \eqref{eq:mu},
\[
 \lambda_{\max}(\Lambda'(\sigma)v)
 \geq\lambda_{\max}(\Lambda'(\sigma)w)
 =r\lambda_{\max}(\Lambda'(\sigma)(w/r))
 \geq r\mu.
\]
For distinct $\sigma,\widetilde\sigma$ with $\sum_j\widetilde\sigma_j\leq\sum_j\sigma_j$, the tangent inequality now gives
\[
 \lambda_{\max}(\Lambda(\widetilde\sigma)-\Lambda(\sigma))
 \geq\lambda_{\max}(\Lambda'(\sigma)(\widetilde\sigma-\sigma))
 \geq\mu\norm{\widetilde\sigma-\sigma}_\infty>0.
\]
Thus $\Lambda(\widetilde\sigma)\not\preceq\Lambda(\sigma)$, which proves converse monotonicity \eqref{eq:continuum-converse} by contraposition.
\end{proof}

\subsection{Proofs of the continuum recovery results}\label{sec:continuum-proof}
We first use converse monotonicity \eqref{eq:continuum-converse} to prove exact recovery.

\begin{namedproof}{Proof of Theorem~\ref{thm:continuum-exact}}
The true coefficient $\widehat\sigma$ is feasible. Lemma~\ref{lem:directional} gives
\[
 \Lambda(\sigma)\preceq\widehat Y,\quad\sigma\ne\widehat\sigma
 \quad\Longrightarrow\quad
 \sum_{j=1}^n\sigma_j>\sum_{j=1}^n\widehat\sigma_j,
\]
which proves unique optimality. To verify convexity, let $Y$ be self-adjoint and let $\Lambda(\sigma),\allowbreak\Lambda(\widetilde\sigma)\preceq Y$. Loewner convexity yields
\[
 \Lambda((1-t)\sigma+t\widetilde\sigma)
 \preceq(1-t)\Lambda(\sigma)+t\Lambda(\widetilde\sigma)
 \preceq Y,\qquad 0\leq t\leq1.
\]
Hence the feasible set is convex, and the objective is linear.
\end{namedproof}

We next derive the stability estimates from the derivative bound \eqref{eq:continuum-cone} and the tangent inequality \eqref{eq:continuum-tangent}.

\begin{namedproof}{Proof of Theorem~\ref{thm:continuum-stability}}
To apply \eqref{eq:continuum-cone} to an arbitrary $v\in\R^n$, choose $\varepsilon\in\{-1,1\}$ so that $\varepsilon v$ has nonpositive component sum. Linearity of $\Lambda'(\sigma)$ and $\norm{\varepsilon v}_\infty=\norm{v}_\infty$ give
\[
 \mu\norm{v}_\infty
 \leq\lambda_{\max}(\varepsilon\Lambda'(\sigma)v)
 \leq\norm{\Lambda'(\sigma)v},
\]
which proves \eqref{eq:continuum-linearized}.

Exchanging $\sigma$ and $\widetilde\sigma$ if necessary, assume $\sum_{j=1}^n\widetilde\sigma_j\leq\sum_{j=1}^n\sigma_j$. Then \eqref{eq:continuum-tangent} and \eqref{eq:continuum-cone} yield
\[
 \begin{aligned}
 \norm{\Lambda(\widetilde\sigma)-\Lambda(\sigma)}
 &\geq\lambda_{\max}\bigl(\Lambda(\widetilde\sigma)-\Lambda(\sigma)\bigr)\\
 &\geq\lambda_{\max}\bigl(\Lambda'(\sigma)(\widetilde\sigma-\sigma)\bigr)\\
 &\geq\mu\norm{\widetilde\sigma-\sigma}_\infty.
 \end{aligned}
\]
This proves \eqref{eq:continuum-inverse} and injectivity.
\end{namedproof}

Finally, we bound the reconstruction error for noisy data.

\begin{namedproof}{Proof of Corollary~\ref{cor:continuum-noise}}
The noise bound implies $\widehat Y\preceq Y^\delta+\delta\mathrm I$, so $\widehat\sigma$ is feasible. Continuity of $\Lambda$ makes the feasible set closed in $[a,b]^n$, and Lemma~\ref{lem:continuum-order} makes it convex. Compactness of the box gives a minimizer.

For any minimizer $\sigma^\delta$, optimality gives
\[
 \sum_{j=1}^n\sigma_j^\delta\leq\sum_{j=1}^n\widehat\sigma_j,
\]
while the tangent inequality, feasibility and the noise bound give
\[
 \begin{aligned}
 \Lambda'(\widehat\sigma)(\sigma^\delta-\widehat\sigma)
 &\preceq\Lambda(\sigma^\delta)-\widehat Y\\
 &\preceq Y^\delta-\widehat Y+\delta\mathrm I
 \preceq2\delta\mathrm I.
 \end{aligned}
\]
Thus \eqref{eq:continuum-cone} yields
\[
 \mu\norm{\sigma^\delta-\widehat\sigma}_\infty
 \leq\lambda_{\max}\bigl(\Lambda'(\widehat\sigma)(\sigma^\delta-\widehat\sigma)\bigr)
 \leq2\delta.
\]
\end{namedproof}

\section{Convex recovery in the complete electrode model}\label{sec:cem}
For the CEM, the recovery proof again reduces to a lower bound for the derivative in directions with nonpositive component sum. We obtain this bound in two ways. Sections~\ref{sec:approx-framework} and~\ref{sec:cem-results} transfer the continuum estimate along a refining family of arrays. Section~\ref{sec:finite-tests} instead tests the derivative of a single prescribed array at finitely many conductivities.

\subsection{Complete electrode model}\label{sec:cem-model}
The inclusions $P_1,\ldots,P_n$, the background conductivity $\sigma_b$, and the admissible box $[a,b]^n$ are as in \eqref{eq:conductivity}. We replace the continuum boundary conditions in \eqref{eq:continuum-boundary} with the CEM conditions, which describe current injection through finite electrodes and account for contact impedances.

Let $e_1,\ldots,e_L\subset\partial\Omega$ be nonempty, relatively open, connected, mutually disjoint electrodes, which are boundary arcs for $m=2$ and surface patches for $m=3$. We assume the same fixed contact impedance on every electrode: $z_\ell=z>0$, $\ell=1,\ldots,L$. Total currents and electrode voltages belong to
\[
 \R^L_\diamond=\left\{I\in\R^L:\sum_{\ell=1}^L I_\ell=0\right\},
 \qquad \mathcal H=H^1(\Omega)\oplus\R^L_\diamond,
\]
where $\R^L_\diamond$ has the Euclidean inner product. For $I\in\R^L_\diamond$, the state $(u_\sigma^I,U_\sigma^I)\in\mathcal H$ satisfies
\begin{equation}\label{eq:cem-boundary}
 \begin{aligned}
 \nabla\cdot(\sigma\nabla u_\sigma^I)&=0&&\text{in }\Omega,\\
 \sigma\partial_\nu u_\sigma^I&=0
       &&\text{on }\partial\Omega\setminus\bigcup_{\ell=1}^L e_\ell,\\
 u_\sigma^I+z\sigma\partial_\nu u_\sigma^I&=U_{\sigma,\ell}^I
       &&\text{on }e_\ell,\\
 \int_{e_\ell}\sigma\partial_\nu u_\sigma^I\,ds&=I_\ell
       &&\ell=1,\ldots,L.
 \end{aligned}
\end{equation}
The voltage gauge is $\sum_\ell U_{\sigma,\ell}^I=0$. Define
\[
 \mathcal B_{\sigma,z}((u,U),(w,W))
 =\int_\Omega\sigma\nabla u\cdot\nabla w\,dx
  +\frac1z\sum_{\ell=1}^L\int_{e_\ell}(u-U_\ell)(w-W_\ell)\,ds.
\]
The weak formulation is
\begin{equation}\label{eq:cem-weak}
 \mathcal B_{\sigma,z}((u_\sigma^I,U_\sigma^I),(w,W))=I\cdot W,
 \qquad(w,W)\in\mathcal H.
\end{equation}
For each $I\in\R^L_\diamond$, problem \eqref{eq:cem-weak} has a unique solution in $\mathcal H$ \cite{Somersalo1992}. The corresponding electrode voltages define the forward map
\[
 F:[a,b]^n\longrightarrow\mathcal L(\R^L_\diamond),
 \qquad F(\sigma)I=\Lambda_{\sigma,z}I=U_\sigma^I.
\]
Each $F(\sigma)$ is self-adjoint on $\R^L_\diamond$. 
The electrode configuration and fixed contact impedance are suppressed in the notation.

The electrode map $F$ is continuously Fr\'echet differentiable with respect to the conductivity \cite{Harrach2019,KaipioEtAl2000}. For fixed $\sigma$ and $I$, denote the state derivative in a direction $v\in\R^n$ by $(u'[v],U'[v])\in\mathcal H$. Differentiating \eqref{eq:cem-weak} gives
\[
 \mathcal B_{\sigma,z}((u'[v],U'[v]),(w,W))
 =-\sum_{j=1}^nv_j\int_{P_j}\nabla u_\sigma^I\cdot\nabla w\,dx,
 \qquad(w,W)\in\mathcal H.
\]
Thus $(F'(\sigma)v)I=U'[v]$. Testing with the state for $J\in\R^L_\diamond$ yields
\begin{equation}\label{eq:cem-derivative}
 ((F'(\sigma)v)I)\cdot J
 =-\sum_{j=1}^nv_j\int_{P_j}
       \nabla u_\sigma^I\cdot\nabla u_\sigma^J\,dx,
 \qquad I,J\in\R^L_\diamond.
\end{equation}
For each $v$, the operator $F'(\sigma)v$ is self-adjoint on $\R^L_\diamond$.

The contact term is independent of $\sigma$, so the energy argument in Lemma~\ref{lem:continuum-order} applies to $\mathcal B_{\sigma,z}$. Hence $F$ is monotone decreasing and Loewner convex on $[a,b]^n$. For $\sigma,\widetilde\sigma\in[a,b]^n$ and $v,w\in\R^n$, Lemma~3.3 of Ref.~\refcite{Harrach2019} and \eqref{eq:cem-derivative} yield
\begin{align}
 v\leq w&\quad\Longrightarrow\quad
 F'(\sigma)v\succeq F'(\sigma)w,\label{eq:cem-derivative-order}\\
 F(\widetilde\sigma)-F(\sigma)&\succeq
 F'(\sigma)(\widetilde\sigma-\sigma).\label{eq:cem-tangent}
\end{align}

\subsection{Continuum approximation of the CEM derivative}\label{sec:approx-framework}
Our aim is to establish the CEM counterpart of converse monotonicity \eqref{eq:continuum-converse} for sufficiently fine electrode arrays. We approximate the full-boundary continuum derivative by the lifted CEM derivative to transfer the positive lower bound in \eqref{eq:mu} to electrode measurements.

The localized potentials used in Section~\ref{sec:localization} cannot be constructed with a fixed electrode array. Indeed, for fixed $\sigma$, unique continuation makes the energy in each inclusion a positive definite quadratic form on $\R^L_\diamond$. By compactness of the unit current sphere, the ratio of the energy in one inclusion to the total energy in the others is bounded.

In this subsection and Section~\ref{sec:cem-results}, we retain the hypotheses of Theorem~\ref{thm:continuum-stability} with $\Sigma=\partial\Omega$ and impose (H0)--(H2) below. The constants in the electrode assumptions (H1)--(H2) are uniform across the family \cite{Hyvonen2009,GardeStaboulis2017}.

\begin{description}
\item[(H0)] \textit{Smooth boundary background.} The known background $\sigma_b$ admits a positive smooth extension to a neighborhood of $\partial\Omega$.
\item[(H1)] Each $e_\ell$ is contained in a relatively open connected extended electrode $\widetilde e_\ell$. These cells are mutually disjoint and cover $\partial\Omega$ up to a set of surface measure zero. Define
\[
 h_L=\max_{1\leq\ell\leq L}\operatorname{diam}(\widetilde e_\ell),
 \qquad \frac{|e_\ell|}{|\widetilde e_\ell|}\geq c_E>0.
\]
Here $h_L$ is the maximal Euclidean diameter, while $|e_\ell|$ and $|\widetilde e_\ell|$ are boundary measures in dimension $m-1$. For a refining family, require $h_L\to0$. The constant $c_E$ is common to the family.
\item[(H2)] Define $P_L:L^2(\partial\Omega)\to\R^L$ and $Q_L:\R^L\to L^2(\partial\Omega)$ by
\[
 (P_Lf)_\ell=\frac1{|e_\ell|}\int_{e_\ell}f\,ds,
 \qquad Q_LI=\sum_{\ell=1}^L I_\ell\chi_{\widetilde e_\ell}.
\]
There is a common constant $C_E$ such that
\[
 \norm{(\mathrm I-Q_LP_L)f}_{L^2(\partial\Omega)}
 \leq C_Eh_L\inf_{c\in\R}\norm{f+c}_{H^1(\partial\Omega)},
 \quad f\in H^1(\partial\Omega).
\]
\end{description}

\begin{remark}\label{rem:cem-boundary-background}
Since the inclusions are compactly contained in $\Omega$, (H0) provides a fixed boundary neighborhood in which all admissible conductivities coincide with the same known smooth function. This is the boundary regularity condition used in the CEM approximation framework \cite{Harrach2019}.
\end{remark}

For $g\in L^2_\diamond(\partial\Omega)$, the adjoint of $Q_L$ gives the total current on each extended electrode,
\begin{equation}\label{eq:lifting}
 (Q_L^*g)_\ell=\int_{\widetilde e_\ell}g\,ds,
 \qquad \sum_{\ell=1}^L(Q_L^*g)_\ell=\int_{\partial\Omega}g\,ds=0,
\end{equation}
by H1. In the reverse direction, let $\Pi_0 f=f-|\partial\Omega|^{-1}\int_{\partial\Omega}f\,ds$ denote the projection onto $L^2_\diamond(\partial\Omega)$. On the zero-mean spaces, the adjoint of $Q_L^*$ is $\Pi_0Q_L$, since
{
\[
 I\cdot Q_L^*g=\pair{Q_LI}{g}=\pair{\Pi_0Q_LI}{g},
 \qquad I\in\R^L_\diamond,\quad g\in L^2_\diamond(\partial\Omega).
\]
}
Thus $\Pi_0Q_L(F'(\sigma)w)Q_L^*$ acts on the same space as $\Lambda'(\sigma)w$. To compare the current norms, Cauchy--Schwarz on each extended electrode gives, for $g\in L^2(\partial\Omega)$,
\begin{equation}\label{eq:lifting-norm}
 \norm{Q_L^*g}_2^2
 =\sum_{\ell=1}^L\left|\int_{\widetilde e_\ell}g\,ds\right|^2
 \leq\left(\max_{1\leq\ell\leq L}|\widetilde e_\ell|\right)
       \norm{g}_{L^2(\partial\Omega)}^2.
\end{equation}
Since $\partial\Omega$ is smooth and each extended electrode has diameter at most $h_L$,
{
\[
 \max_{1\leq\ell\leq L}|\widetilde e_\ell|\leq C_\Omega h_L^{m-1}
 \qquad\text{for all sufficiently small }h_L,
\]
}
where $C_\Omega$ depends only on $\partial\Omega$.

{\emergencystretch=1em
Estimate \eqref{eq:lifting-norm} controls the norm of the electrode current $Q_L^*g$ in terms of the boundary current $g$. It remains to compare the corresponding derivative measurements. For our model, the derivative approximation in Lemma~3.4 of Ref.~\refcite{Harrach2019} can be justified by the interior estimate below.} The following proposition combines this approximation with \eqref{eq:lifting-norm} to transfer the continuum lower bound \eqref{eq:mu} to sufficiently fine electrode arrays.\par

\begin{proposition}\label{prop:cem}
Under the full-boundary hypotheses of Theorem~\ref{thm:continuum-stability}, assume (H0)--(H2), and let $\mu$ be the full-boundary margin in \eqref{eq:mu}. There exists $C>0$, independent of $\sigma$, $w$ and the admissible electrode configuration, such that
\begin{equation}\label{eq:approximation}
 \sup_{\substack{\sigma\in[a,b]^n\\w\in\mathcal S_n}}
 \norm{\Lambda'(\sigma)w-\Pi_0Q_L(F'(\sigma)w)Q_L^*}
 \leq Ch_L.
\end{equation}
Choose $h_0>0$ so that $Ch_0<\mu/2$ and the preceding geometric estimate holds for $h_L<h_0$. For every such configuration,
\begin{equation}\label{eq:native-margin}
 \lambda_{\max}(F'(\sigma)w)
 \geq\mu_L:=\frac{\mu-Ch_L}{\max_{1\leq\ell\leq L}|\widetilde e_\ell|},
 \qquad\sigma\in[a,b]^n,\quad w\in\mathcal S_n.
\end{equation}
In particular,
\[
 \mu_L\geq\frac{\mu-Ch_L}{C_\Omega h_L^{m-1}}
 >\frac{\mu}{2C_\Omega h_L^{m-1}}>0.
\]
\end{proposition}
\begin{proof}
Let $K=\bigcup_jP_j$, and let $u_g$ and $v_g$ denote
the continuum and CEM potentials corresponding to
$g$ and $Q_L^*g$, respectively.
The weak formulations and (H1)--(H2), combined with
a Neumann duality argument for loads supported in $K$,
give
\[
 \|\nabla(u_g-v_g)\|_{L^2(K)}
 \le Ch_L\|g\|_{L^2(\partial\Omega)}.
\]
Indeed, (H0) provides a fixed smooth boundary neighborhood
where the dual solution satisfies homogeneous Neumann
conditions; boundary regularity and uniform ellipticity
yield the required boundary $H^1$ estimate, uniformly
over the conductivity box.
The derivative identities
\eqref{eq:continuum-derivative} and
\eqref{eq:cem-derivative}, together with the uniform
state energy bounds and $|w_j|\le1$, then imply
\eqref{eq:approximation}.

For a unit boundary current $g$, \eqref{eq:approximation} yields
\[
 \left|\pair{(\Lambda'(\sigma)w-\Pi_0Q_L(F'(\sigma)w)Q_L^*)g}{g}\right|
 \leq Ch_L.
\]
Taking the supremum over such currents and using \eqref{eq:mu},
\[
 \begin{aligned}
 \lambda_{\max}(\Pi_0Q_L(F'(\sigma)w)Q_L^*)
 &\geq\lambda_{\max}(\Lambda'(\sigma)w)-Ch_L\\
 &\geq\mu-Ch_L>\mu/2>0.
 \end{aligned}
\]
In particular, $\lambda_{\max}(F'(\sigma)w)>0$. The lifting bound \eqref{eq:lifting-norm} therefore gives
\[
 \begin{aligned}
 \mu-Ch_L
 &\leq\lambda_{\max}(\Pi_0Q_L(F'(\sigma)w)Q_L^*)\\
 &\leq\norm{Q_L^*}^2\lambda_{\max}(F'(\sigma)w)\\
 &\leq\left(\max_{1\leq\ell\leq L}|\widetilde e_\ell|\right)
       \lambda_{\max}(F'(\sigma)w).
 \end{aligned}
\]
This is \eqref{eq:native-margin} in the Euclidean total-current norm.
\end{proof}

\subsection{Recovery from sufficiently fine electrodes}\label{sec:cem-results}
For an electrode array with $h_L<h_0$ as in Proposition~\ref{prop:cem}, estimate \eqref{eq:native-margin} gives a positive lower bound $\mu_L$ on the normalized zero-sum directions $\mathcal S_n$. By the same comparison as in \eqref{eq:boundary-reduction}, the derivative order \eqref{eq:cem-derivative-order} extends this bound to all directions with nonpositive component sum:
\begin{equation}\label{eq:cone-bound}
 \sum_{j=1}^n v_j\leq0\quad\Longrightarrow\quad
 \lambda_{\max}(F'(\sigma)v)
 \geq\mu_L\norm{v}_\infty.
\end{equation}
This is the electrode analogue of \eqref{eq:continuum-cone}. As in Section~\ref{sec:continuum-proof}, it yields the nonlinear and linearized stability estimates below.

\begin{theorem}[CEM uniqueness and stability]\label{thm:cem-stability}
Let the assumptions of Proposition~\ref{prop:cem} hold. Let $h_0>0$ be the threshold chosen there, uniform over the admissible electrode family, so that $h_L<h_0$ ensures $Ch_L<\mu/2$ and hence $\mu_L>0$. For every configuration with $h_L<h_0$, all $\sigma,\widetilde\sigma\in[a,b]^n$ and $v\in\R^n$ satisfy
\begin{align*}
 \norm{\widetilde\sigma-\sigma}_\infty
 &\leq\frac1{\mu_L}
       \norm{F(\widetilde\sigma)-F(\sigma)},
 \\
 \norm{v}_\infty
 &\leq\frac1{\mu_L}\norm{F'(\sigma)v}.
\end{align*}
Here
\[
 \frac1{\mu_L}
 =\frac{\max_{1\leq\ell\leq L}|\widetilde e_\ell|}{\mu-Ch_L}
 \leq\frac{C_\Omega h_L^{m-1}}{\mu-Ch_L}
 <\frac{2C_\Omega h_L^{m-1}}{\mu}.
\]
In particular, $F$ and each linearization $F'(\sigma)$ are injective.
\end{theorem}
\begin{proof}
For the linearized estimate, apply \eqref{eq:cone-bound} to either $v$ or $-v$, choosing the sign with nonpositive component sum. For the nonlinear estimate, interchange $\sigma$ and $\widetilde\sigma$ if necessary and combine \eqref{eq:cone-bound} with the tangent inequality \eqref{eq:cem-tangent}. This gives both estimates with the same constant $\mu_L$.
\end{proof}

\begin{remark}\label{rem:electrode-threshold}
The threshold $h_0$ gives a sufficient refinement scale, not necessarily the coarsest scale permitting recovery. For a prescribed array, Section~\ref{sec:finite-tests} provides an alternative sufficient condition through finite derivative tests, without requiring knowledge of $h_0$.
\end{remark}

For exact data, \eqref{eq:cone-bound} and the tangent inequality \eqref{eq:cem-tangent} give converse monotonicity for $F$, which singles out the true conductivity as the unique minimizer.

\begin{corollary}\label{cor:cem-exact}
Fix a configuration satisfying Theorem~\ref{thm:cem-stability}, and let $\widehat\sigma\in[a,b]^n$ with $\widehat Y=F(\widehat\sigma)$. The problem
\begin{equation}\label{eq:exact-recovery}
 \min_{\sigma\in[a,b]^n}\sum_{j=1}^n\sigma_j
 \quad\text{subject to}\quad
 F(\sigma)\preceq\widehat Y
\end{equation}
is convex and has the unique minimizer $\widehat\sigma$.
\end{corollary}
\begin{proof}
The argument for \eqref{eq:continuum-converse}, with \eqref{eq:cone-bound}, gives
\begin{equation}\label{eq:converse}
 F(\widetilde\sigma)\preceq F(\sigma),\quad\widetilde\sigma\ne\sigma
 \quad\Longrightarrow\quad
 \sum_{j=1}^n\widetilde\sigma_j>\sum_{j=1}^n\sigma_j.
\end{equation}
This proves unique optimality. Convexity follows from the Loewner convexity of $F$, as in Theorem~\ref{thm:continuum-exact}.
\end{proof}

For noisy data, relaxing the operator constraint by $\delta\mathrm I$ keeps the true conductivity feasible.
\begin{corollary}\label{cor:cem-noise}
Fix a configuration satisfying Theorem~\ref{thm:cem-stability}. Let $\widehat\sigma\in[a,b]^n$, $\widehat Y=F(\widehat\sigma)$, and suppose that $Y^\delta\in\mathcal L(\R^L_\diamond)$ is self-adjoint and
\begin{equation}\label{eq:noise-bound}
 \norm{Y^\delta-\widehat Y}\leq\delta,
 \qquad\delta\geq0.
\end{equation}
The problem
\begin{equation}\label{eq:noisy-recovery}
 \min_{\sigma\in[a,b]^n}\sum_{j=1}^n\sigma_j
 \quad\text{subject to}\quad
 F(\sigma)\preceq Y^\delta+\delta\mathrm I
\end{equation}
is convex, admits a minimizer, and every minimizer $\sigma^\delta$ satisfies
\[
 \norm{\sigma^\delta-\widehat\sigma}_\infty
 \leq\frac{2\delta}{\mu_L}
 =\frac{2\delta\max_{1\leq\ell\leq L}|\widetilde e_\ell|}{\mu-Ch_L}.
\]
\end{corollary}
\begin{proof}
The noise bound makes $\widehat\sigma$ feasible. Continuity and Loewner convexity of $F$ give a nonempty compact convex feasible set. The optimality and error argument of Corollary~\ref{cor:continuum-noise}, with \eqref{eq:cone-bound}, yields the stated bound for every minimizer.
\end{proof}

\subsection{Finite derivative tests for a fixed electrode configuration}\label{sec:finite-tests}
For sufficiently fine arrays, recovery follows from Section~\ref{sec:cem-results}. We now derive a finite sufficient condition for the derivative bound \eqref{eq:cone-bound} on a prescribed configuration of $L\geq3$ electrodes. The condition is amenable to numerical evaluation through finitely many matrix eigenvalue tests at prescribed auxiliary conductivities.

Using derivative comparisons of the type developed in Ref.~\refcite{Harrach2022}, we first reduce the required directions to a finite set. Let $\mathbf e_j$ be the standard coordinate vectors in $\R^n$ and put
\begin{equation}\label{eq:finite-critical-directions}
 \mathbf e'_j=\boldsymbol1-\mathbf e_j,
 \qquad q_j=(n-1)\mathbf e'_j-\mathbf e_j,
 \qquad j=1,\ldots,n.
\end{equation}
To see why these directions suffice, take $v\ne0$ with $\sum_i v_i\leq0$, choose $j$ attaining its smallest component and set $s=-v_j>0$. Since every component is at least $-s$, we have $v_i\leq-\sum_{\ell\ne i}v_\ell\leq(n-1)s$. Consequently,
\[
 v\leq s q_j,\qquad \norm{v}_\infty\leq(n-1)s,
 \qquad F'(\sigma)v\succeq sF'(\sigma)q_j.
\]
It therefore suffices to bound $\lambda_{\max}(F'(\sigma)q_j)$ from below, uniformly in $\sigma$ and $j$.

\subsubsection{Construction and interpretation of the derivative tests}
For each $j$ we seek finitely many points $z_{j,k}$ and a direction $d_j$ such that for every $\sigma\in[a,b]^n$ there is a $k$ with
\begin{equation}\label{eq:test-sandwich}
 q_j\leq\frac{\sigma-z_{j,k}}{\rho a}\leq d_j.
\end{equation}
Choose $0<\rho\leq1/n$ and $0<\Delta<\rho a$. For $k=1,\ldots,N:=\lceil(b-a)/\Delta\rceil$, set
\begin{equation}\label{eq:test-grid}
\begin{aligned}
 z_{j,k}&=a\boldsymbol1-\rho a q_j+(k-1)\Delta\mathbf e_j,\\
 d_j&=q_j+\frac{b-a}{\rho a}\mathbf e'_j+\frac{\Delta}{\rho a}\mathbf e_j.
\end{aligned}
\end{equation}
The $j$th coordinate of $z_{j,k}$ is $a+\rho a+(k-1)\Delta$, and the others equal $a-(n-1)\rho a\geq\rho a>0$. Thus $F$ and $F'$ are defined at these points even when they lie outside the box. Since $N\Delta\geq b-a$, we can choose $k$ with
\[
 0\leq\sigma_j-a-(k-1)\Delta\leq\Delta.
\]
Together with $0\leq\sigma_i-a\leq b-a$ for $i\ne j$, this gives \eqref{eq:test-sandwich}.

Define the finite-test margin
\[
 \lambda_{\rho,\Delta}
 :=\min_{\substack{1\leq j\leq n\\1\leq k\leq N}}
      \lambda_{\max}(F'(z_{j,k})d_j).
\]
Its positivity requires all $nN$ test operators to have a positive maximum eigenvalue. By the energy identity, with $u=u^I_{z_{j,k}}$,
\begin{equation}\label{eq:weighted-energy}
\begin{aligned}
 ((F'(z_{j,k})d_j)I)\cdot I
 &= \Bigl(1-\frac{\Delta}{\rho a}\Bigr)\int_{P_j}|\nabla u|^2\,dx \\
 &\quad -\sum_{i\ne j}(d_j)_i\int_{P_i}|\nabla u|^2\,dx.
\end{aligned}
\end{equation}
Each test asks for a current whose weighted energy in $P_j$ exceeds the total weighted energy in the other inclusions. The current may depend on $j,k$.

\begin{remark}\label{rem:finite-harrach}
For fixed $\rho$, increasing {the test spacing} $\Delta$ can reduce the number
$n\lceil(b-a)/\Delta\rceil$ of derivative tests. {A larger spacing}, however,
requires stronger concentration of the current energy in the selected
inclusion. Its weight $1-\Delta/(\rho a)$ decreases while the weight $n-1+(b-a)/(\rho a)$ on the remaining inclusions stays fixed.
Unless otherwise stated, we take $\rho=1/n$ and set $\Delta=\rho a/2=a/(2n)$ in the thoracic experiments.
For this $\rho$, $(z_{j,k})_i=\rho a$ and $(d_j)_i=b/(\rho a)-1$ for $i\ne j$. For $0<\rho<1/n$, these alternative values also satisfy \eqref{eq:test-sandwich}, since $n-1\leq1/\rho-1$.
\end{remark}

\subsubsection{Uniform bounds and recovery from finite tests}
We now show that positivity of the finite tests yields a uniform derivative bound and guarantees exact recovery and stability.

\begin{lemma}\label{lem:finite-test}
Fix $L\geq3$ nonempty, connected, mutually disjoint and relatively open electrodes $e_\ell\subset\partial\Omega$, with common contact impedance $z>0$. Let $0<\rho\leq1/n$ and $0<\Delta<\rho a$, and define the tests above. If $\lambda_{\rho,\Delta}>0$, then
\begin{equation}\label{eq:finite-uniform}
 \lambda_{\max}(F'(\sigma)q_j)\geq\lambda_{\rho,\Delta},
 \qquad\sigma\in[a,b]^n,\quad j=1,\ldots,n.
\end{equation}
\end{lemma}
\begin{proof}
Fix $\sigma$ and $j$, and choose $k$ so that $0\leq\sigma_j-a-(k-1)\Delta\leq\Delta$. Then $q_j\leq(\sigma-z_{j,k})/(\rho a)\leq d_j$. By derivative order \eqref{eq:cem-derivative-order} and the tangent inequality \eqref{eq:cem-tangent} at both endpoints,
{
\[
 \begin{aligned}
 F'(\sigma)q_j
 &\succeq\frac1{\rho a}F'(\sigma)(\sigma-z_{j,k})\\
 &\succeq\frac1{\rho a}\bigl(F(\sigma)-F(z_{j,k})\bigr)\\
 &\succeq\frac1{\rho a}F'(z_{j,k})(\sigma-z_{j,k})\\
 &\succeq F'(z_{j,k})d_j.
 \end{aligned}
\]
}
Taking maximum eigenvalues gives
\[
 \lambda_{\max}(F'(\sigma)q_j)
 \geq\lambda_{\max}(F'(z_{j,k})d_j)
 \geq\lambda_{\rho,\Delta}.
\]
The minimum defining $\lambda_{\rho,\Delta}$ covers {every auxiliary point}, so the bound holds throughout $[a,b]^n$.
\end{proof}

\begin{remark}\label{rem:finite-two-pixels}
For $n=2$, write $d=(1,-1)$, so that $q_1=(-1,1)=-d$ and $q_2=(1,-1)=d$. Lemma~\ref{lem:finite-test} therefore gives $\lambda_{\max}(F'(\sigma)d)\geq\lambda_{\rho,\Delta}$ and $\lambda_{\min}(F'(\sigma)d)\leq-\lambda_{\rho,\Delta}$ throughout the box. The admissible reference range becomes $0<\rho\leq1/2$ and the test count is $2N$. Corollary~\ref{cor:finite-recovery} below gives the inverse stability constant $1/\lambda_{\rho,\Delta}$ and the noise bound $2\delta/\lambda_{\rho,\Delta}$. 
\end{remark}

Combining \eqref{eq:finite-uniform} with the first direction comparison gives the half-space estimate \eqref{eq:cone-bound} with $\lambda_{\rho,\Delta}/(n-1)$ in place of $\mu_L$. The recovery results of Section~\ref{sec:cem-results} then follow for the prescribed array.

\begin{corollary}\label{cor:finite-recovery}
Under the hypotheses of Lemma~\ref{lem:finite-test}, including $\lambda_{\rho,\Delta}>0$, converse monotonicity \eqref{eq:converse} holds. For every $\sigma,\widetilde\sigma\in[a,b]^n$ and $v\in\R^n$,
\begin{align*}
 \norm{\widetilde\sigma-\sigma}_\infty
 &\leq\frac{n-1}{\lambda_{\rho,\Delta}}
       \norm{F(\widetilde\sigma)-F(\sigma)},\\
 \norm{v}_\infty
 &\leq\frac{n-1}{\lambda_{\rho,\Delta}}\norm{F'(\sigma)v}.
\end{align*}
In particular, $F$ and each linearization $F'(\sigma)$ are injective. For every $\widehat\sigma\in[a,b]^n$ with $\widehat Y=F(\widehat\sigma)$, problem \eqref{eq:exact-recovery} is convex and has the unique minimizer $\widehat\sigma$. If $Y^\delta$ is self-adjoint and satisfies \eqref{eq:noise-bound}, problem \eqref{eq:noisy-recovery} is convex, admits a minimizer, and every minimizer satisfies
\[
 \norm{\sigma^\delta-\widehat\sigma}_\infty
 \leq\frac{2(n-1)\delta}{\lambda_{\rho,\Delta}}.
\]
\end{corollary}
\begin{proof}
Let $v\ne0$ with $\sum_iv_i\leq0$. Choose $j$ attaining its smallest component and put $s=-v_j>0$. The direction comparison at the beginning of this section gives
\[
 F'(\sigma)v\succeq sF'(\sigma)q_j,
 \qquad s\geq\frac{\norm{v}_\infty}{n-1}.
\]
Together with \eqref{eq:finite-uniform}, this proves
\begin{equation}\label{eq:finite-cone}
 \sum_{i=1}^n v_i\leq0
 \quad\Longrightarrow\quad
 \lambda_{\max}(F'(\sigma)v)
 \geq\frac{\lambda_{\rho,\Delta}}{n-1}\norm{v}_\infty.
\end{equation}
The zero direction also satisfies this estimate. The tangent inequality gives \eqref{eq:converse}, and the arguments in Section~\ref{sec:continuum-proof} apply with $F$ and $\lambda_{\rho,\Delta}/(n-1)$. In particular, every noisy minimizer satisfies $\sum_j\sigma_j^\delta\leq\sum_j\widehat\sigma_j$ and
\[
 F'(\widehat\sigma)(\sigma^\delta-\widehat\sigma)
 \preceq F(\sigma^\delta)-\widehat Y
 \preceq Y^\delta-\widehat Y+\delta\mathrm I
 \preceq2\delta\mathrm I.
\]
Applying \eqref{eq:finite-cone} gives the noise bound.
\end{proof}

\begin{remark}[Weighted objectives]\label{rem:weighted-two-layers}
For $c\in(0,\infty)^n$ put $C=\operatorname{diag}(c_1,\ldots,c_n)$. Minimizing $c^\top\sigma$ amounts to minimizing the sum of the scaled conductivities $\widetilde\sigma_j=c_j\sigma_j$. The map $\widetilde\sigma\mapsto F(C^{-1}\widetilde\sigma)$ on $\prod_{j=1}^n[c_ja,c_jb]$ still satisfies \eqref{eq:cem-derivative-order} and \eqref{eq:cem-tangent}. For sufficiently fine arrays, the arguments of Sections~\ref{sec:approx-framework} and~\ref{sec:cem-results} apply to the compact set of directions $\norm v_\infty=1$, $c^\top v\leq0$. Indeed, each such $v$ has a negative component, as required for the localized potentials in Lemma~\ref{lem:continuum-margin}, and the proof of \eqref{eq:approximation} only uses $|v_i|\leq1$. The required resolution may depend on $c$.

In the original variables, normalizing the $j$th component to $-1$ gives the directions
\[
 q_j=c_j C^{-1}\bigl((n-1)\mathbf e'_j-\mathbf e_j\bigr)
 =-\mathbf e_j+(n-1)\sum_{i\ne j}\frac{c_j}{c_i}\mathbf e_i .
\]
In \eqref{eq:test-grid} and \eqref{eq:weighted-energy} replace $\rho,\Delta$ by $\rho_j,\Delta_j$, where $\rho_j>0$, $\rho_j(q_j)_i<1$ for $i\ne j$ and $0<\Delta_j<\rho_j a$. Take $1\leq k\leq\lceil(b-a)/\Delta_j\rceil$ and set
\begin{equation}\label{eq:weighted-certificate}
 \lambda(c):=\min_{j,k}\frac{\lambda_{\max}(F'(z_{j,k})d_j)}{\norm{q_j}_\infty}.
\end{equation}
{The auxiliary points $z_{j,k}$ and directions $d_j$ depend on the test parameters $\rho_j$ and $\Delta_j$. We suppress this dependence in $\lambda(c)$.}
If $\lambda(c)>0$, Corollary~\ref{cor:finite-recovery} holds for the weighted objective with $(n-1)/\lambda_{\rho,\Delta}$ replaced by $1/\lambda(c)$.

Indeed, for $v\ne0$ with $c^\top v\leq0$, choose $j$ minimizing $c_iv_i$ and put $s=-v_j>0$. Since $-c_js\leq c_iv_i\leq(n-1)c_js$, we have $v\leq s q_j$ and $\norm v_\infty\leq s\norm{q_j}_\infty$. The auxiliary points are positive and \eqref{eq:test-sandwich} still holds with $\rho_j$ in place of $\rho$. Thus the proof of Lemma~\ref{lem:finite-test} gives
\[
 \lambda_{\max}(F'(\sigma)v)\geq s\lambda_{\max}(F'(\sigma)q_j)
 \geq s\norm{q_j}_\infty\lambda(c)\geq\lambda(c)\norm v_\infty.
\]
This gives the noise bound $2\delta/\lambda(c)$ in the original variables. For $\rho_j=1/n$ and $\Delta_j=\Delta$ we recover $\lambda(\boldsymbol1)=\lambda_{\rho,\Delta}/(n-1)$.

\begingroup
Every $c$ with $\lambda(c)>0$ yields exact recovery from exact data. Since $F^{-1}$ is independent of $c$, Corollary~\ref{cor:finite-recovery} gives, for any nonempty finite set $\mathcal C$ of such weights,
\[
 \operatorname{Lip}(F^{-1})\leq\frac{1}{\max_{c\in\mathcal C}\lambda(c)} .
\]
When noise perturbs the data, different weights may yield different reconstructions. The weight that maximizes $\lambda(c)$ need not give the most accurate one. In practice, the true conductivity is unknown, so we cannot compare reconstruction errors directly. We therefore solve the weighted problem for each $c\in\mathcal C$ and select the reconstruction $\sigma_c^\delta$ with the smallest residual $\norm{F(\sigma_c^\delta)-Y^\delta}$.
\endgroup
\end{remark}

\section{Numerical implementation and experiments}\label{sec:numerics}
For thoracic EIT we use equal weights, verify the finite derivative tests and examine the effects of measurement noise and discretization. We then consider a bubble column, where the central conductivity is difficult to recover, and use the measured data to choose its weight.

\subsection{Discretization and reconstruction}\label{sec:numerical-protocol}
We use equally spaced electrodes covering half of the boundary, with contact impedance $z=10^{-4}$ in the computational coordinates. We generate triangular meshes with Gmsh \cite{GeuzaineRemacle2009}. The edges of the triangles follow polygonal approximations of the prescribed inclusion boundaries. Each triangle thus belongs to a single region. We use continuous piecewise affine potentials and an orthonormal basis of the full space $\R^L_\diamond$ of electrode currents. With load matrix $\mathbf B_h$, the discrete response is
\begin{equation}\label{eq:discrete-response}
 F_h(\sigma)=\mathbf B_h^\top\stiffMat{h}(\sigma)^{-1}\mathbf B_h,
 \qquad \stiffMat{h}(\sigma)=\stiffMat{h,0}+\sum_{j=1}^n\sigma_j\stiffMat{h,j}.
\end{equation}
Here $\stiffMat{h,0}$ contains the background and contact terms, and $\stiffMat{h,j}$ is the stiffness matrix for unit conductivity on $P_j$. The same $L-1$ solutions give
\begin{equation}\label{eq:discrete-derivative}
 F_h'(\sigma)v=-\mathbf B_h^\top\stiffMat{h}(\sigma)^{-1}
 \Bigl(\sum_{j=1}^n v_j\stiffMat{h,j}\Bigr)
 \stiffMat{h}(\sigma)^{-1}\mathbf B_h .
\end{equation}

Let $h_i$ and $h_d$ denote the target mesh sizes for inversion and data generation. In setting S we use the same mesh for both tasks. In setting D we generate an independent, finer data mesh \cite{KaipioSomersalo2007}. Both meshes fit the prescribed interfaces, although the polygonal approximations may differ. For a true conductivity $\widehat\sigma$, we set
\[
 Y^0=F_{h_d}(\widehat\sigma),\qquad Y^\delta=Y^0+\delta E,\qquad
 \delta=\noiseRel\norm{Y^0},
\]
where $E$ is a symmetrized Gaussian matrix scaled to unit spectral norm. For each realization we keep $E$ fixed as we vary the noise level. We refer to setting S with $\delta=0$ as perfect data. We compute a minimizer $\sigma^\delta$ of
\begin{equation}\label{eq:numerical-pixel-recovery}
 \min_{\sigma\in[a,b]^n}\sum_{j=1}^n\sigma_j
 \quad\text{subject to}\quad F_{h_i}(\sigma)\preceq Y^\delta+\delta I.
\end{equation}
We use equal weights for all thoracic reconstructions. In Section~\ref{sec:central-weight} we vary the weight assigned to the conductivity $\sigma_9$ of the central inclusion. We eliminate the interior degrees of freedom by static condensation as in Ref.~\refcite{Harrach2026Globalized} and solve the resulting semidefinite problem by a primal--dual interior-point method with Nesterov--Todd scaling. We check feasibility, the duality gap and the state residual in the full discretization.

For each mesh pair, let $\sigma^0$ denote the reconstruction from noiseless data. We measure the error relative to the true conductivity $\widehat\sigma$ and the change relative to $\sigma^0$ by
\[
 e_{\noiseRel}=\norm{\sigma^\delta-\widehat\sigma}_\infty,\qquad
 s_{\noiseRel}=\norm{\sigma^\delta-\sigma^0}_\infty .
\]
In setting D, the relaxation in \eqref{eq:numerical-pixel-recovery} accounts only for measurement noise. Indeed, with $\eta_h=\norm{F_{h_i}(\widehat\sigma)-F_{h_d}(\widehat\sigma)}$, we only have
\[
 \norm{Y^\delta-F_{h_i}(\widehat\sigma)}\leq\delta+\eta_h.
\]
The mesh discrepancy may therefore render $\widehat\sigma$ infeasible, and the noise estimate for a common forward map need not apply.

\begingroup
\setlength{\intextsep}{11pt plus 2pt minus 2pt}
\setlength{\textfloatsep}{12pt plus 2pt minus 2pt}
\setlength{\floatsep}{12pt plus 2pt minus 2pt}
\newcommand{\resulttable}{\small\renewcommand{\arraystretch}{1.11}\setlength{\tabcolsep}{3pt}}
\newcommand{\mapheader}[1]{%
 & & \multicolumn{2}{c}{Same mesh (S)} & \multicolumn{2}{c}{Independent meshes (D)}\\
 \cmidrule(lr){3-4}\cmidrule(lr){5-6}
 & Truth & $\delta=0$ & $\noiseRel=10^{-#1}$ & $\delta=0$ & $\noiseRel=10^{-#1}$\\[2pt]}
\newcommand{\bubblepic}[2]{\raisebox{-.5\height}{\includegraphics[width=.146\linewidth]{figures/2026-12-16_bubble64/#1_#2.pdf}}}
\newcommand{\bubblerow}[1]{\bubblepic{#1}{0}&\bubblepic{#1}{1}&\bubblepic{#1}{2}&\bubblepic{#1}{3}&\bubblepic{#1}{4}}
\newcommand{\bubblegrid}[1]{%
\small\setlength{\tabcolsep}{1pt}
\begin{tabular*}{\linewidth}{@{\extracolsep{\fill}}r*{5}{c}@{}}
\mapheader{4}
B1 & \bubblerow{B0_#1}\\[3pt]
B2 & \bubblerow{B4_#1}
\end{tabular*}\\[3pt]
\includegraphics[width=.55\linewidth]{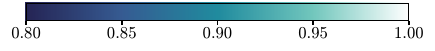}}

\subsection{Thoracic electrical impedance tomography}\label{sec:application-thorax}
The thoracic model combines the EIDORS adult-male chest and lung contours \cite{EIDORSThorax} with an elliptical heart. To simulate ventilation monitoring during breathing, we prescribe three profiles representing different degrees of lung aeration (Table~\ref{tab:thorax-profiles}). Starting from T1, we increase the conductivity in the left lung alone in T2 and in both lungs in T3, keeping the heart conductivity fixed. The two endpoint values for the lungs and the heart conductivity are taken from Table~1 of Ref.~\refcite{Stein2022} at $100\,\mathrm{kHz}$. We use a background conductivity of $0.36\,\mathrm{S/m}$ and $52$ electrodes for the reconstructions.

\begin{table}[!htbp]\centering
\caption{Thoracic conductivity profiles in $\mathrm{S/m}$ for ventilation monitoring.}\label{tab:thorax-profiles}
\resulttable
\begin{tabular*}{\linewidth}{@{\extracolsep{\fill}}cccc@{}}\toprule
Profile & Right lung $P_1$ & Left lung $P_2$ & Heart $P_3$\\\midrule
T1 & 0.11 & 0.11 & 0.22\\
T2 & 0.11 & 0.18 & 0.22\\
T3 & 0.27 & 0.27 & 0.22\\\bottomrule
\end{tabular*}
\end{table}

We take $[a,b]=[0.10,0.28]$ in $\mathrm{S/m}$ for all reconstructions. To study the dependence of the finite tests on the admissible interval, we also consider $b=0.40$.

\subsubsection{Verification of the finite derivative tests}\label{sec:thorax-tests}
The tests depend on the geometry, the electrode array and the admissible box, so a single set of tests covers T1--T3. To examine the effect of including the heart among the unknowns, we first compare two inverse problems on the same thorax. In the first we fix the heart conductivity at $0.22\,\mathrm{S/m}$ and recover only the lungs ($n=2$). In the second we recover all three conductivities ($n=3$). We use $\rho=1/n$ and $\Delta=a/(2n)$ throughout this comparison.

\begin{table}[!htbp]\centering
\caption{Thoracic model. Minimum test value $\lambda_{\rho,\Delta}$ for $a=0.10$ and $h_i=0.025$. Each array covers half the boundary.}\label{tab:thorax-design}
\resulttable
\begin{tabular*}{\linewidth}{@{\extracolsep{\fill}}ccccc@{}}\toprule
&\multicolumn{2}{c}{$n=2$ (lungs)}&\multicolumn{2}{c}{$n=3$ (lungs and heart)}\\
\cmidrule(lr){2-3}\cmidrule(lr){4-5}
$L$ & $b=0.28$ & $b=0.40$ & $b=0.28$ & $b=0.40$\\\midrule
16 & 1.3508 & 0.8468 & $-7.04\times10^{-1}$ & $-1.05\times10^{0}$\\
32 & 2.9121 & 1.7904 & $-2.31\times10^{-3}$ & $-3.43\times10^{-3}$\\
52 & 4.9242 & 3.0247 & $1.84\times10^{-5}$ & $-1.69\times10^{-6}$\\
64 & 6.1145 & 3.7534 & $3.44\times10^{-5}$ & $1.38\times10^{-5}$\\
\bottomrule\end{tabular*}
\end{table}

For the lungs alone, the minimum increases with $L$ for both boxes (Table~\ref{tab:thorax-design}). Increasing $L$ from $52$ to $64$ reduces the Lipschitz bound $1/\lambda_{\rho,\Delta}$ from $0.203$ to $0.164$ for $b=0.28$ and from $0.331$ to $0.266$ for $b=0.40$. With the heart unknown, its tests determine the minimum. At $L=52$ only the smaller box gives a positive minimum. At $L=64$ both minima are positive. Each array has its own fitted mesh.

We now fix $L=52$, $n=3$ and $b=0.28$. With $\rho=1/3$ and $\Delta=1/60$, Lemma~\ref{lem:finite-test} gives $N=\lceil(b-a)/\Delta\rceil=11$. For $j=1,2,3$ the auxiliary points and test directions are
\[
 z_{j,k}=\frac{1}{30}\mathbf e'_j+
 \left(\frac{2}{15}+\frac{k-1}{60}\right)\mathbf e_j,\qquad
 d_j=\frac{37}{5}\mathbf e'_j-\frac12\mathbf e_j,\qquad k=1,\ldots,11.
\]
At each point we compute the largest eigenvalue of the $51\times51$ matrix $F_{h_i}'(z_{j,k})d_j$ using \eqref{eq:discrete-derivative}.

\begin{table}[!htbp]\centering
\caption{Minimum test values and stability bounds for the thoracic model.}\label{tab:thorax-stability}
\resulttable
\begin{tabular*}{\linewidth}{@{\extracolsep{\fill}}cccccc@{}}\toprule
&\multicolumn{3}{c}{Minimum over $k$}&\multicolumn{2}{c}{Bounds in Corollary~\ref{cor:finite-recovery}}\\
\cmidrule(lr){2-4}\cmidrule(lr){5-6}
$h_i$ & Right lung & Left lung & Heart & $2/\lambda_{\rho,\Delta}$ & $4/\lambda_{\rho,\Delta}$\\\midrule
\csname @@input\endcsname tables/2026-12-15_stability_overview.tex
\bottomrule\end{tabular*}
\end{table}

All $33$ tests are positive on each mesh. The minimum for the heart is more than five orders of magnitude smaller than that for either lung (Table~\ref{tab:thorax-stability}).

By \eqref{eq:discrete-response} and \eqref{eq:discrete-derivative}, the discrete map satisfies the derivative order and tangent inequalities. For $n=3$, Corollary~\ref{cor:finite-recovery} thus gives the inverse Lipschitz bound $2/\lambda_{\rho,\Delta}$ and, for data generated with the same map, the error bound $4\delta/\lambda_{\rho,\Delta}$.

\FloatBarrier
\subsubsection{Effects of measurement noise and mesh refinement}\label{sec:matched-noise}
We reconstruct all three profiles with equal weights and $b=0.28$. To separate the effects of measurement noise and discretization, we first fix the inversion mesh at $h_i=0.025$ ($7\,655$ nodes) and vary the mesh used to generate the data. Using three distinct random seeds, we generate three realizations of the normalized noise matrix $E$. We use each realization for all three profiles, both mesh settings and all five relative noise levels $\noiseRel=10^{-6},10^{-5},\ldots,10^{-2}$.

In setting S we use the inversion mesh to generate the data. 
For perfect data the maximum error over T1--T3 is below $5\times10^{-9}\,\mathrm{S/m}$.

\begin{figure}[!htbp]\centering
\subfloat[Error in S]{\includegraphics[width=.324\linewidth]{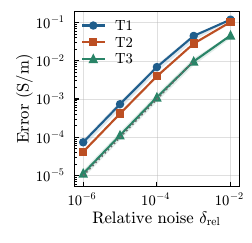}}\hfill%
\subfloat[Error in D]{\includegraphics[width=.324\linewidth]{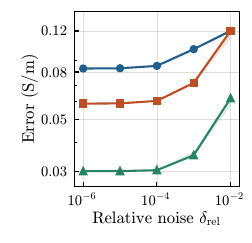}}\hfill%
\subfloat[Noise effect in D]{\includegraphics[width=.324\linewidth]{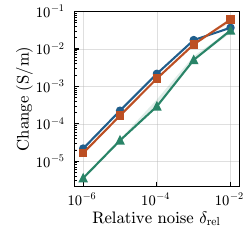}}%
\caption{Thoracic model. Panels (a) and (b) show the error $\norm{\sigma^\delta-\widehat\sigma}_\infty$. Panel (c) compares the noisy and noiseless reconstructions on the same pair of independent meshes. It shows the maximum absolute difference over the three organs, $s_{\noiseRel}=\max_{1\le j\le 3}|\sigma_j^\delta-\sigma_j^0|$. Curves and shaded bands give the median and range over three noise realizations. The dotted line in (a) has slope one.}\label{fig:thorax-noise}
\end{figure}

At low noise levels the error in S is nearly proportional to $\delta$ (Figure~\ref{fig:thorax-noise}(a)). Decreasing $\noiseRel$ from $10^{-5}$ to $10^{-6}$ reduces the error by a factor of $9.92$--$10.02$ across the nine combinations of profiles and noise realizations. At $\noiseRel=10^{-6}$ the median error for T1 is $7.43\times10^{-5}\,\mathrm{S/m}$, whereas the error bounds for T1--T3 range from $7.5$ to $10.6\,\mathrm{S/m}$ and exceed the width of the admissible interval.

In setting D, the discrepancy between the data and inversion meshes made the noiseless problem \eqref{eq:numerical-pixel-recovery} infeasible for all three profiles at $h_d=0.018$. We therefore use an independent mesh with $h_d=0.0125$ ($20\,233$ nodes), for which all three problems are feasible.

In setting D, the noiseless reconstruction has a discretization error $e_0$. The reverse triangle inequality gives $|e_{\noiseRel}-e_0|\leq s_{\noiseRel}$. When the change in Figure~\ref{fig:thorax-noise}(c) is small, the error in panel (b) is therefore close to $e_0$. For T1, reducing $\noiseRel$ from $10^{-4}$ to $10^{-6}$ lowers the median change from $2.18\times10^{-3}$ to $2.19\times10^{-5}\,\mathrm{S/m}$. The median error falls only from $0.0850$ to $0.0828\,\mathrm{S/m}$, in agreement with the noiseless error $e_0\approx0.0828\,\mathrm{S/m}$.

\begin{table}[!htbp]
\centering
\caption{Thoracic reconstructions and maximum errors 
in S/m for the first noise realization.}
\label{tab:thoracic_reconstructions}
\resulttable
\begin{tabular*}{\linewidth}{@{\extracolsep{\fill}}ccccccc@{}}
\toprule
Profile & Mesh & $\delta_{\mathrm{rel}}$ 
& Right lung & Left lung & Heart & $e_{\delta_{\mathrm{rel}}}$ \\
\midrule
\multirow{6}{*}[-2pt]{T1}
 & Truth & -- & 0.1100 & 0.1100 & 0.2200 & -- \\
\addlinespace[2pt]
 & \multirow{2}{*}{S} 
 & $0$ & 0.1100 & 0.1100 & 0.2200 & $2.49\times10^{-9}$ \\
 & & $10^{-3}$ & 0.1182 & 0.1205 & 0.1857 & 0.0343 \\
\addlinespace[2pt]
 & \multirow{3}{*}{D} 
 & $0$ & 0.1305 & 0.1370 & 0.1372 & 0.0828 \\
 & & $10^{-3}$ & 0.1331 & 0.1407 & 0.1207 & 0.0993 \\
 & & $10^{-2}$ & 0.1270 & 0.1310 & 0.1000 & 0.1200 \\
\midrule
\multirow{6}{*}[-2pt]{T2}
 & Truth & -- & 0.1100 & 0.1800 & 0.2200 & -- \\
\addlinespace[2pt]
 & \multirow{2}{*}{S} 
 & $0$ & 0.1100 & 0.1800 & 0.2200 & $4.87\times10^{-9}$ \\
 & & $10^{-3}$ & 0.1187 & 0.1866 & 0.1940 & 0.0260 \\
\addlinespace[2pt]
 & \multirow{3}{*}{D} 
 & $0$ & 0.1276 & 0.1952 & 0.1614 & 0.0586 \\
 & & $10^{-3}$ & 0.1313 & 0.1965 & 0.1481 & 0.0719 \\
 & & $10^{-2}$ & 0.1357 & 0.1952 & 0.1091 & 0.1109 \\
\midrule
\multirow{6}{*}[-2pt]{T3}
 & Truth & -- & 0.2700 & 0.2700 & 0.2200 & -- \\
\addlinespace[2pt]
 & \multirow{2}{*}{S} 
 & $0$ & 0.2700 & 0.2700 & 0.2200 & $2.25\times10^{-9}$ \\
 & & $10^{-3}$ & 0.2724 & 0.2726 & 0.2123 & 0.0077 \\
\addlinespace[2pt]
 & \multirow{3}{*}{D} 
 & $0$ & 0.2753 & 0.2776 & 0.1899 & 0.0301 \\
 & & $10^{-3}$ & 0.2765 & 0.2778 & 0.1850 & 0.0350 \\
 & & $10^{-2}$ & 0.2790 & 0.2800 & 0.1630 & 0.0570 \\
\bottomrule
\end{tabular*}
\end{table}

\begin{figure}[!htbp]\centering
\small\setlength{\tabcolsep}{1.2pt}%
\newcommand{\sdpanel}[2]{\raisebox{-.5\height}{\includegraphics[width=.17\linewidth]{figures/2026-12-15_panels/thorax_sd_#1_#2.pdf}}}%
\begin{tabular*}{\linewidth}{@{\extracolsep{\fill}}r*{5}{c}@{}}
\mapheader{3}
T1 & \sdpanel{T1}{0} & \sdpanel{T1}{1} & \sdpanel{T1}{2} & \sdpanel{T1}{3} & \sdpanel{T1}{4}\\[1pt]
T2 & \sdpanel{T2}{0} & \sdpanel{T2}{1} & \sdpanel{T2}{2} & \sdpanel{T2}{3} & \sdpanel{T2}{4}\\[1pt]
T3 & \sdpanel{T3}{0} & \sdpanel{T3}{1} & \sdpanel{T3}{2} & \sdpanel{T3}{3} & \sdpanel{T3}{4}
\end{tabular*}\\[3pt]
\includegraphics{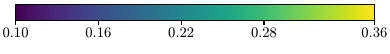}
\caption{True and reconstructed thoracic conductivities in $\mathrm{S/m}$ for T1--T3. Each mesh setting is shown without noise and with the same noise realization at $\noiseRel=10^{-3}$.}\label{fig:thorax-maps}
\end{figure}

At $\noiseRel=10^{-3}$, the reconstructed lung conductivities distinguish the three simulated ventilation states in both mesh settings for the noise realization shown in Table~\ref{tab:thoracic_reconstructions} and Figure~\ref{fig:thorax-maps}. Relative to T1, the conductivity increases appreciably only in the left lung for T2 and in both lungs for T3.
\FloatBarrier
The largest error occurs in the heart for all three profiles. For T1, the true heart conductivity is $0.22\,\mathrm{S/m}$, whereas the reconstructed values are $0.1857$ in S and $0.1207\,\mathrm{S/m}$ in D. Even without measurement noise, the latter reaches only $0.1372\,\mathrm{S/m}$.

To examine the effect of refining the inversion mesh, we generate noiseless data once for each profile on a finer mesh with $h_d=0.009$ ($40\,018$ nodes) and use the same data on all three inversion meshes in Table~\ref{tab:thorax-stability}. The change in the data mesh accounts for the different errors at $h_i=0.025$ here and in Table~\ref{tab:thoracic_reconstructions}.

\begin{table}[!htbp]\centering
\caption{Maximum errors $e_0$ in $\mathrm{S/m}$ for fixed noiseless data with $h_d=0.009$.}\label{tab:thorax-refine}
\resulttable
\begin{tabular*}{\linewidth}{@{\extracolsep{\fill}}ccccc@{}}\toprule
$h_i$ & Nodes & T1 & T2 & T3\\\midrule
\csname @@input\endcsname tables/2026-12-15_mesh_errors.tex
\bottomrule\end{tabular*}
\end{table}
\begin{figure}[!htbp]\centering
\small\setlength{\tabcolsep}{3pt}%
\newcommand{\refpanel}[2]{\includegraphics[width=.276\linewidth]{figures/2026-12-15_panels/thorax_refine_#1_#2.pdf}}%
\begin{tabular*}{.92\linewidth}{@{\extracolsep{\fill}}ccc@{}}
$h_i=0.025$ & $h_i=0.018$ & $h_i=0.0125$\\[2pt]
\refpanel{mesh}{0} & \refpanel{mesh}{1} & \refpanel{mesh}{2}\\
\refpanel{error}{0} & \refpanel{error}{1} & \refpanel{error}{2}\\
$e_0=0.09373$ & $e_0=0.09091$ & $e_0=0.03157$
\end{tabular*}\\[3pt]
\includegraphics{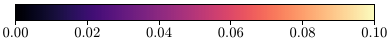}
\caption{Inversion-mesh refinement for T1 with fixed noiseless data. Top row, the same portion of each mesh near the heart boundary. Bottom row, absolute errors in $\mathrm{S/m}$ on the full domain.}\label{fig:thorax-refine}
\end{figure}

\FloatBarrier
As the inversion mesh is refined, the maximum error decreases for each profile, with the largest reduction in the last step (Table~\ref{tab:thorax-refine}). For T1 the reconstructed heart conductivity increases from $0.1263$ to $0.1291$ and then to $0.1884\,\mathrm{S/m}$ (Figure~\ref{fig:thorax-refine}).

\clearpage
\setlength{\intextsep}{6pt plus 1pt minus 1pt}
\subsection{Electrical impedance tomography in a bubble column}\label{sec:application-bubble}
We consider the recovery of nine inclusion conductivities in a bubble column. The nine inclusions follow the arrangement of the spargers in Ref.~\refcite{Hollenberg2026}. The column has diameter $104\,\mathrm{mm}$. The centers of $P_1,\ldots,P_8$ lie on a circle of radius $30\,\mathrm{mm}$, numbered clockwise from the top, and $P_9$ lies at the center of the column. In this synthetic model we choose radii of $3\,\mathrm{mm}$ for the outer inclusions and $12.5\,\mathrm{mm}$ for the central one. We scale lengths by the column radius. The background conductivity is $1\,\mathrm{S/m}$, and all nine inclusion conductivities are unknown in $[0.8,1]\,\mathrm{S/m}$.
We use $h_i=0.00625$ and $h_d=0.0045$ throughout. \begingroup
We consider two profiles B1 and B2. In both profiles the conductivities in $P_1,\ldots,P_8$, in order, are
\[
 (0.90,0.88,0.90,0.91,0.87,0.92,0.86,0.89)\,\mathrm{S/m}.
\]
The conductivity in $P_9$ is $0.93\,\mathrm{S/m}$ for B1 and $0.85\,\mathrm{S/m}$ for B2. We use the same normalized noise matrix for both profiles and all weights.
\endgroup

\subsubsection{Reconstruction with equal weights}\label{sec:bubble-tests}
We first test equal weights with $(\rho_j,\Delta_j)=(0.02425,0.0097)$ for $j\leq8$ and $(\rho_9,\Delta_9)=(0.1,0.02)$. For $L=32$, all $168$ outer tests pass but all ten central tests fail, giving $\lambda(\boldsymbol1)=-2.65\times10^{-8}$. For $L=64$, all $178$ tests pass with $\lambda(\boldsymbol1)=4.05\times10^{-13}$. We thus report reconstructions only for $L=64$, with $113\,481$ inversion and $202\,593$ data mesh nodes.

\begingroup
With perfect data, equal weights recover all nine conductivities to within $2\times10^{-9}\,\mathrm{S/m}$ for both profiles (Figure~\ref{fig:bubble-equal}). At $\noiseRel=10^{-4}$ on the same mesh, the central estimates increase to $0.9431$ and $0.8663\,\mathrm{S/m}$ for B1 and B2, respectively. On independent meshes, even noiseless data yield $1.0000$ and $0.9306\,\mathrm{S/m}$ in $P_9$. At $\noiseRel=10^{-4}$ both estimates reach the upper bound $1\,\mathrm{S/m}$.

\begin{figure}[!htbp]
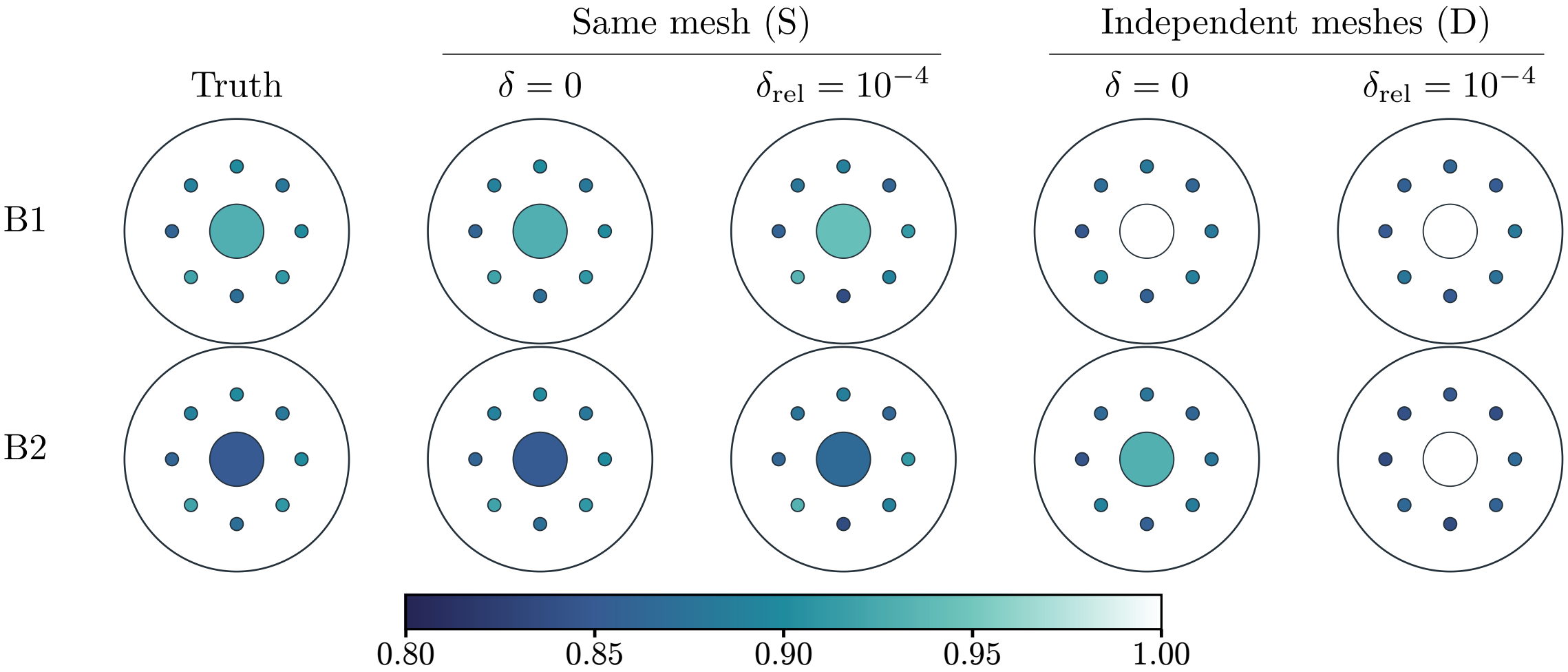
\centering\setlength{\abovecaptionskip}{5pt}\setlength{\belowcaptionskip}{0pt}
\bubblegrid{100}
\caption{Equal weights with $64$ electrodes. True and reconstructed conductivities in $\mathrm{S/m}$ for B1 and B2. White denotes the background value $1\,\mathrm{S/m}$.}\label{fig:bubble-equal}
\end{figure}
\FloatBarrier
\endgroup
\clearpage
\subsubsection{Choice of the central weight by the data residual}\label{sec:central-weight}
We vary only the weight of the central inclusion. For $c=(1,\ldots,1,c_9)^\top$, we first check the sufficient condition $\lambda(c)>0$ in Remark~\ref{rem:weighted-two-layers}. For the outer inclusions we set
\[
 \rho_j=0.02425\min\{1,5c_9\},\qquad \Delta_j=0.4\,\rho_j,\qquad j=1,\ldots,8.
\]
For the central inclusion $P_9$ we take
\[
 (\rho_9,\Delta_9)=
 \begin{cases}
 (0.2,0.04), & c_9\in\{0.02,0.1,0.2\},\\
 (0.025,0.002), & c_9\in\{0.6,1,1.5,2\},\\
 (0.1,0.04)/c_9, & c_9\in\{5,10\}.
 \end{cases}
\]

\begingroup
\setlength{\intextsep}{6pt plus 1pt minus 1pt}
\begin{table}[!htbp]\centering
\caption{Test margins and inverse Lipschitz bounds for the bubble column with $64$ electrodes.}\label{tab:bubble-weights}
\resulttable
\begin{tabular*}{\linewidth}{@{\extracolsep{\fill}}ccc@{\qquad}ccc@{}}\toprule
$c_9$ & $\lambda(c)$ & $1/\lambda(c)$ & $c_9$ & $\lambda(c)$ & $1/\lambda(c)$\\
\cmidrule(r){1-3}\cmidrule(l){4-6}
$0.02$ & $1.66\times10^{-9}$ & $6.02\times10^8$ & $1.5$ & $4.20\times10^{-13}$ & $2.38\times10^{12}$\\
$0.1$ & $4.45\times10^{-8}$ & $2.25\times10^7$ & $2$ & $1.28\times10^{-13}$ & $7.82\times10^{12}$\\
$0.2$ & $1.63\times10^{-7}$ & $6.14\times10^6$ & $5$ & $-3.78\times10^{-16}$ & --\\
$0.6$ & $6.49\times10^{-10}$ & $1.54\times10^9$ & $10$ & $-3.78\times10^{-16}$ & --\\
$1$ & $2.09\times10^{-12}$ & $4.79\times10^{11}$ & & &\\
\bottomrule\end{tabular*}
\end{table}
\endgroup

As shown in Table~\ref{tab:bubble-weights}, seven of the nine weights yield a positive margin. We exclude $c_9=5$ and $10$ from the comparison. The largest computed margin occurs at $c_9=0.2$ and gives an upper bound of $6.14\times10^6$ for the inverse Lipschitz constant of the discrete map, subject to numerical accuracy.
\FloatBarrier

To choose among these seven weights, we minimize $\sum_{j=1}^8\sigma_j+c_9\sigma_9$ subject to the constraints in \eqref{eq:numerical-pixel-recovery} for each weight and compare the resulting data residuals $R(c_9)=\norm{F_{h_i}(\sigma_c^\delta)-Y^\delta}$ in the operator norm (Figure~\ref{fig:bubble-res}).
\begingroup
\setlength{\intextsep}{6pt plus 1pt minus 1pt}
\setlength{\textfloatsep}{8pt plus 1pt minus 1pt}
\begin{figure}[!htbp]\centering
\includegraphics[width=.94\linewidth]{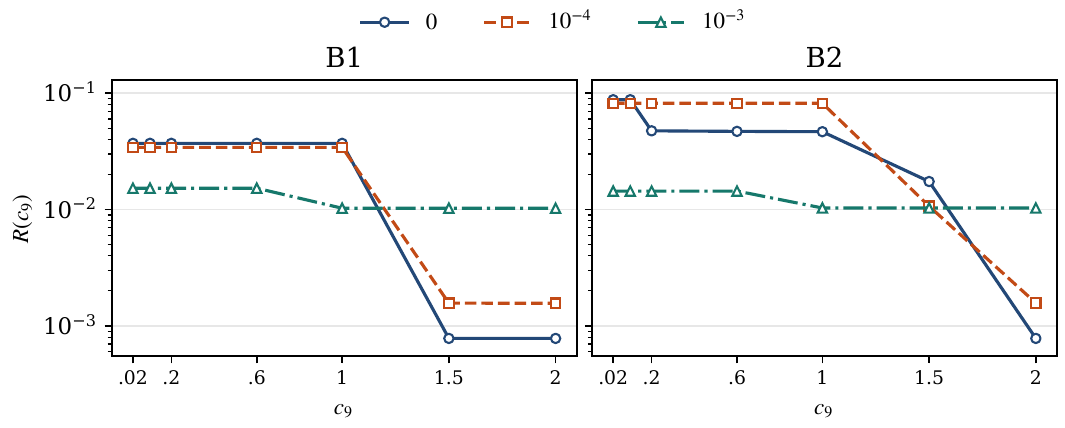}
\caption{Data residuals on independent meshes for B1 and B2. The three curves correspond to relative noise levels $\noiseRel=0$, $10^{-4}$ and $10^{-3}$. Markers indicate the seven weights with $\lambda(c)>0$.}\label{fig:bubble-res}
\end{figure}
\clearpage

At $\noiseRel=10^{-4}$, the residual is smallest for both profiles at $c_9=2$, whereas the test margin is largest at $c_9=0.2$. Increasing $c_9$ from $1$ to $2$ reduces the residual from $0.034284$ to $0.001566$ for B1 and from $0.081941$ to $0.001572$ for B2. At $\noiseRel=10^{-3}$, the residuals for $c_9=1$, $1.5$ and $2$ agree to six decimal places.

We thus select $c_9=2$ using only the data at $\noiseRel=10^{-4}$ and retain this weight throughout Figure~\ref{fig:bubble-maps}. On independent meshes at this noise level, the absolute error in $P_9$ decreases from $0.0700$ to $0.0064\,\mathrm{S/m}$ for B1 and from $0.1500$ to $0.0060\,\mathrm{S/m}$ for B2 (Table~\ref{tab:bubble-values}).

\begin{figure}[!htbp]
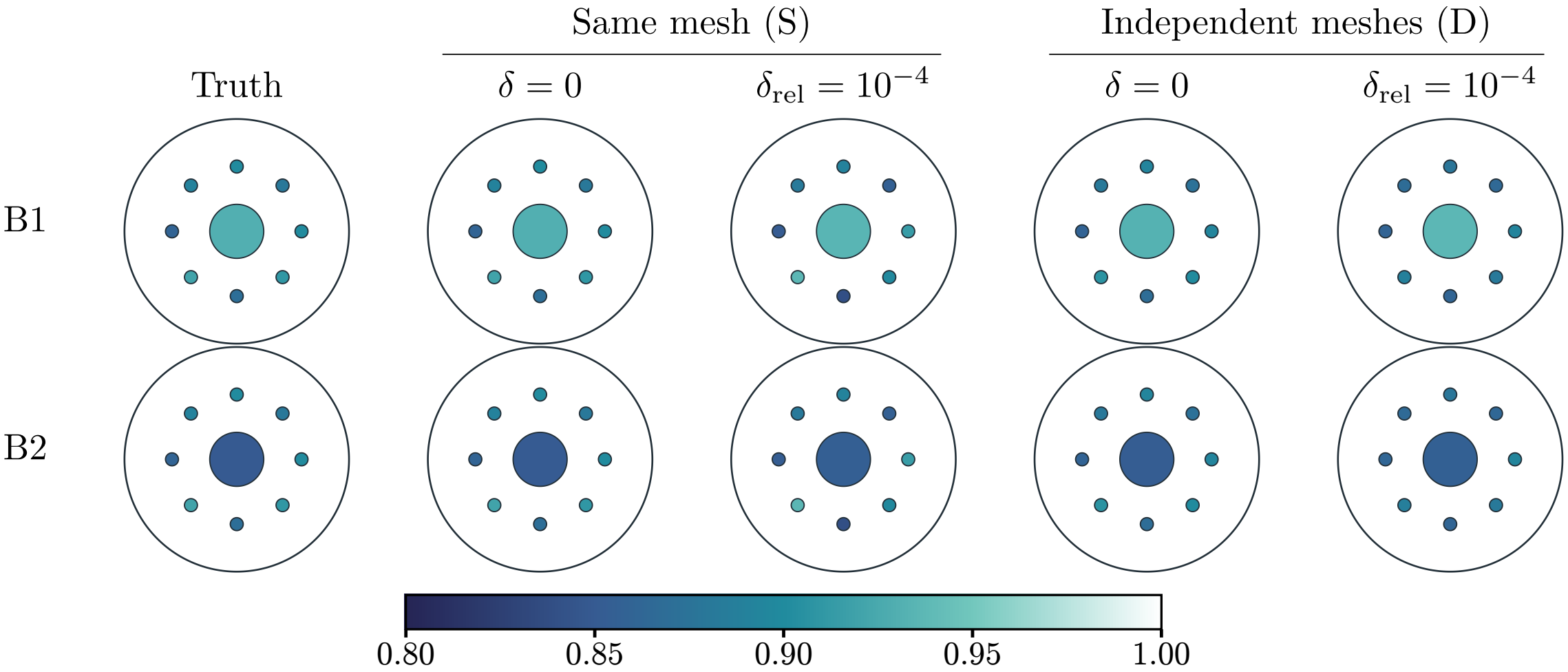
\centering\setlength{\abovecaptionskip}{5pt}\setlength{\belowcaptionskip}{0pt}
\bubblegrid{200}
\caption{Reconstructions with $c_9=2$ using the same settings and color scale as in Figure~\ref{fig:bubble-equal}.}\label{fig:bubble-maps}
\end{figure}

\begin{table}[!htbp]\centering
\caption{Conductivities in $\mathrm{S/m}$ on independent meshes at $\noiseRel=10^{-4}$ with $64$ electrodes.}\label{tab:bubble-values}
\resulttable
\begin{tabular*}{\linewidth}{@{\extracolsep{\fill}}ccccccc@{}}\toprule
 & \multicolumn{3}{c}{B1} & \multicolumn{3}{c}{B2}\\
\cmidrule(lr){2-4}\cmidrule(lr){5-7}
Inclusion & Truth & $c_9=1$ & $c_9=2$ & Truth & $c_9=1$ & $c_9=2$\\\midrule
$P_1$ & 0.9000 & 0.8623 & 0.8767 & 0.9000 & 0.8475 & 0.8774\\
$P_2$ & 0.8800 & 0.8531 & 0.8643 & 0.8800 & 0.8384 & 0.8631\\
$P_3$ & 0.9000 & 0.8817 & 0.8923 & 0.9000 & 0.8671 & 0.8937\\
$P_4$ & 0.9100 & 0.8736 & 0.8819 & 0.9100 & 0.8593 & 0.8807\\
$P_5$ & 0.8700 & 0.8504 & 0.8602 & 0.8700 & 0.8364 & 0.8609\\
$P_6$ & 0.9200 & 0.8784 & 0.8885 & 0.9200 & 0.8640 & 0.8871\\
$P_7$ & 0.8600 & 0.8493 & 0.8597 & 0.8600 & 0.8348 & 0.8610\\
$P_8$ & 0.8900 & 0.8556 & 0.8673 & 0.8900 & 0.8408 & 0.8663\\
\addlinespace[3pt]
$P_9$ & 0.9300 & 1.0000 & 0.9364 & 0.8500 & 1.0000 & 0.8560\\
\bottomrule\end{tabular*}
\end{table}
\FloatBarrier
\endgroup
\endgroup

\begingroup
\section*{Acknowledgment}
The authors used ChatGPT (OpenAI) to assist with language editing, checking and simplifying proofs, and preparing the numerical experiments and figures. The authors take full responsibility for the content of this manuscript.
\endgroup

\end{document}